\documentclass[10pt,reqno]{amsart}
\usepackage[paperwidth=190mm,paperheight=257mm,
  left=15mm,right=15mm,top=15mm,bottom=15mm]{geometry}
\usepackage[noadjust]{cite}
\usepackage[T1]{fontenc}
\usepackage[colorlinks,urlcolor=black,citecolor=blue,linkcolor=blue]{hyperref}
\usepackage{bm}
\usepackage{amsmath}
\usepackage{mathrsfs}
\usepackage{amsfonts}
\usepackage{amssymb}
\usepackage{amsthm}
\usepackage{graphicx}
\usepackage{xcolor}
\usepackage{tikz}
\usepackage{float}
\usetikzlibrary{arrows.meta,positioning,fit,decorations.pathreplacing}
\usepackage{esint}
\DeclareSymbolFont{CM}{OMX}{cmex}{m}{n}
\DeclareMathSymbol{\sumop}{\mathop}{CM}{"50}
\renewcommand{\sum}{\sumop}

\allowdisplaybreaks[4]

\newtheorem{theorem}{\sc Theorem}[section]

\newtheorem{lemma}{\sc Lemma}[section]
\newtheorem{proposition}{\sc Proposition}[section]
\theoremstyle{definition}
\newtheorem{definition}[theorem]{\sc Definition}
\theoremstyle{remark}
\newtheorem{remark}{Remark}[section]

\newcommand{\Cref}[1]{\eqref{#1}}
\newcommand{\cref}[1]{(\ref{#1})}

\numberwithin{equation}{section}

\begin{document}
\title[Uniqueness for the compressible Navier--Stokes equations]
{Sharp uniqueness of finite-energy weak solutions to the 2--D compressible Navier--Stokes equations}
\author[H. B. Li \quad\&\quad P. Qu]
{Haobin Li $^{*,a}$, \quad Peng Qu $^b$}
\thanks{ E-mails: hbli25@m.fudan.edu.cn  (H. B. Li),\quad pqu@fudan.edu.cn (P. Qu).\\$*$ Corresponding author. E-mails: hbli25@m.fudan.edu.cn  (H. B. Li).}
\dedicatory{
\small
$^a$ School of Mathematical Sciences, \\Fudan University, Shanghai 200433, P. R. China \\
$^b$ School of Mathematical Sciences \\and Shanghai Key Laboratory for Contemporary Applied Mathematics, \\Fudan University, Shanghai 200433, P. R. China
}
\vspace{-5mm}
\begin{abstract}
We prove the uniqueness of finite-energy weak solutions $(\rho,m)\in C([0,T];C^\alpha(\mathbb R^2))
\times C([0,T];L^2(\mathbb R^2;\mathbb R^2))$ to the 2--D compressible Navier--Stokes equations without vacuum.

 The heart of the proof lies in establishing a regularity lifting mechanism for finite-energy weak solutions. First, we establish refined local kinetic energy estimates and parabolic Sobolev estimates, thereby improving the regularity of the finite-energy weak solutions to $\rho^{-1}m\in C([0,T];L^2(\mathbb R^2))\cap L^2(0,T;H^1(\mathbb R^2))$. Then, with the aid of Campanato-type estimates, we construct the Lagrangian coordinates and  use energy estimates to prove the uniqueness of finite-energy weak solutions, for which the regularity threshold is sharp.
 \vskip 2mm
\noindent{Keywords.}  Uniqueness, Sharp threshold,
Compressible Navier-Stokes equations,
Regularity lifting.
\end{abstract}

\maketitle

\section{Introduction}\label{sec:1}
\subsection{Background}
We consider the Cauchy problem of following 2--D compressible Navier--Stokes equations (CNS in short) with the far--field constant-density condition on the whole space $\mathbb R^2$:
\begin{equation}\label{1.1}
\begin{cases}
\partial_t\rho+\operatorname{div}(\rho u)=0,\quad(t,x)\in[0,T]\times\mathbb R^2,\\
\partial_t(\rho u)+\operatorname{div}(\rho u\otimes u)
-\nu^1\Delta u-\nu^2\nabla\operatorname{div}u+\nabla P(\rho)=0,\quad(t,x)\in[0,T]\times\mathbb R^2,\\
\rho(0,x)=\rho_0,\quad u(0,x)=u_0,\quad x\in\mathbb R^2,\\
\rho\rightarrow\rho_{\infty},\quad\text{as}\quad|x|\rightarrow\infty.
\end{cases}
\end{equation}
Here $\rho(t,x)$, $u(t,x)=(u_1(t,x),u_2(t,x))$ and $P(\rho)$ are the density, velocity and pressure respectively. And, $\nu^1>0$ and $\nu^2>0$ are the shear viscosity coefficient and bulk viscosity coefficient respectively. We assume that $P\in C^{0,1}_{\mathrm{loc}}((0,\infty))$. One typical example is the polytropic case $P(\rho)=A \rho^\gamma$,
where $A>0$ and $\gamma>1$.

The compressible Navier--Stokes (CNS) equations are fundamental in fluid dynamics, but compressibility and possible vacuum make their analysis difficult. Their theory developed first for one-dimensional models and later for multidimensional systems. For one-dimensional gas motion, Kanel' \cite{Kanel_DU_1968} studied the basic model, Itaya \cite{Itaya_PJA_1970} proved existence and uniqueness for the initial--value problem, and Kazhikhov–Shelukhin \cite{KazhikhovShelukhin_JAMM_1977} established global unique solvability; Tani \cite{Tani_PRIMS_1977} further treated an initial--boundary value problem. In multidimensional settings, Nash \cite{Nash_BSMF_1962} initiated the Cauchy theory, Serrin \cite{Serrin_ARMA_1959} studied uniqueness, and Solonnikov \cite{Solonnikov_ZNSLOMI_1976} studied boundary solvability. Later, Matsumura–Nishida \cite{MatsumuraNishida_JMKU_1980} treated near--equilibrium heat-conductive gases, Hoff \cite{Hoff_PRSE_1986} constructed solutions with nonsmooth data, and Valli--Zajaczkowski \cite{ValliZajaczkowski_CMP_1986} proved multidimensional global existence.

For large data, Lions \cite{Lions_OUP_1998} developed the finite-energy weak-solution theory, and Feireisl--Novotný--Petzeltová \cite{FeireislNovotnyPetzeltova_jmfm_2001} proved global weak existence. The monographs of Feireisl \cite{Feireisl_OUP_2004} and Novotný--Straškraba \cite{NovotnyStraskraba_OUP_2004}, together with later studies (see Plotnikov--Sokołowski \cite{PlotnikovSokolowski_Birkhauser_2012}, Feireisl--Karper--Pokorný \cite{FeireislKarperPokorny_Birkhauser_2016} and Feireisl--Novotný \cite{FeireislNovotny_Birkhauser_2017}) of compressible-flow theory and singular limits, provide broader accounts.

In 2--D case, Vaigant--Kazhikhov \cite{VaigantKazhikhov_SMJ_1995} proved global existence for density--dependent bulk viscosity, Sun--Zhang \cite{SunZhang_SciChinaMath_2011} gave a blow-up criterion, and Ducomet--Nečasová \cite{DucometNecasova_Nonlinearity_2013} studied density-dependent viscosities. Jiu--Wang--Xin proved global well--posedness in weighted spaces \cite{JiuWangXin_JDE_2013}, and later constructed large--data classical solutions in the plane \cite{JiuWangXin_PhysD_2018}. Other work treats Navier--slip boundaries \cite{Cao_JMP_2023}, radial flows in a solid ball \cite{HuangSuYanYu_JDE_2024}, dimension reduction \cite{BellaFeireislNovotny_AAM_2014,Zhang_JIA_2020}, inviscid limits \cite{Sueur_JMFM_2014}, planar rarefactions \cite{LiWang_SJMA_2018,FeireislNovotny_AIHP_2021}, numerical approximation \cite{GallouetHerbinMalteseNovotny_IMAJNA_2016}, and planar shocks \cite{ChenChengVasseurWang_arXiv_2026}.

Furthermore, vacuum leads to another difficulty, namely that momentum no longer determines velocity on vacuum regions. Li--Liang \cite{LiLiang_JMPA_2014} proved local classical solvability in two dimensions. Jiu--Wang--Xin \cite{JiuWangXin_JMFM_2014}, Huang--Li \cite{HuangLi_JMPA_2016}, and Fang--Guo \cite{FangGuo_ZAMP_2016} established global strong-solution results, while Ding--Huang--Liu \cite{DingHuangLiu_JMP_2018} obtained global classical solutions. Li--Xin \cite{LiXin_AnnPDE_2019} studied global behavior, Shang \cite{Shang_JMAA_2020} treated the full system, Huang--Li \cite{HuangLi_SIAM_2022} considered the whole-space Cauchy problem, and Fan--Li--Li \cite{FanLiLi_ARMA_2022} proved strong and weak existence in bounded domains. Wang--Zhong \cite{WangZhong_arXiv_2026} recently constructed higher-regularity weak solutions with far-field vacuum and unbounded density. 

In addition, weak solutions have also been studied in the presence of discontinuities, concentration, and rough density. Hoff studied global solutions and strong convergence for discontinuous data \cite{Hoff_jde_1995,Hoff_arma_1995}, two-dimensional singularity surfaces \cite{Hoff_cpam_2002}, and uniqueness under additional assumptions \cite{Hoff_siam_2006}. Mellet--Vasseur \cite{MelletVasseur_cpde_2007} derived additional integrability. Two-dimensional works include symmetric isothermal flows \cite{JiangZhang_iumj_2002}, global weak existence \cite{Perepelitsa_siam_2006,JiangJiangYin_dcds_2014}, density-dependent viscosity \cite{ZhangFang_siam_2010}, Dirichlet and stationary problems \cite{FrehseSteinhauerWeigant_arma_2010,FrehseSteinhauerWeigant_jmfm_2011}, steady heat-conducting flows \cite{NovotnyPokorny_applmath_2011}, Radon-transform methods \cite{PlotnikovWeigant_siam_2015}, and concentration sets \cite{Hu_arma_2019}. For rough density, Danchin--Fanelli--Paicu \cite{DanchinFanelliPaicu_apde_2020} proved well-posedness with bounded density, Danchin--Mucha \cite{DanchinMucha_cpam_2023} treated discontinuous density, and Zodji \cite{Zodji_aihpc_2026} constructed discontinuous solutions. Generalized and dissipative measure-valued frameworks were developed by Abbatiello--Feireisl--Novotn\'y \cite{AbbatielloFeireislNovotny_DCDS_2021} and Feireisl--Gwiazda--\'{S}wierczewska-Gwiazda--Wiedemann \cite{FeireislGwiazdaSwierczewskaGwiazdaWiedemann_CVPDE_2016}. More recently, Pescatore--Violini \cite{PescatoreViolini_arXiv_2026} proved uniqueness for two-dimensional bounded-density solutions under additional divergence and regularity assumptions.

Another important approach to the CNS is the relative entropy method, which provides weak-strong uniqueness. Germain \cite{Germain_JMFM_2011} proved this for the isentropic system, and Feireisl--Jin--Novotn\'y \cite{FeireislJinNovotny_JMFM_2012} developed the relative-entropy principle. Feireisl--Novotn\'y \cite{FeireislNovotny_ARMA_2012} extended it to the full Navier--Stokes--Fourier system, while Feireisl \cite{Feireisl_DCDS_2012} treated complete fluids. Subsequent works address unbounded or moving domains \cite{JessleJinNovotny_SIMA_2013,Doboszczak_AML_2016,KremlNecasovaPiasecki_PRSE_2020}, density-dependent or degenerate viscosities \cite{BreschNobleVila_CRMath_2016,Haspot_CMS_2017}, and hard-sphere, non-monotone, or general pressure laws \cite{FeireislLuNovotny_SciChinaMath_2018,Feireisl_CPDE_2019,Chaudhuri_NARWA_2019}. Extensions include suitable weak and measure-valued solutions \cite{FeireislNovotnySun_IUMJ_2011,Chaudhuri_JMFM_2020,Chaudhuri_NODEA_2024,FeireislGwiazdaSwierczewskaGwiazdaWiedemann_CVPDE_2016}, near-vacuum models \cite{FeireislNovotny_Nonlinearity_2021}, inflow-outflow data \cite{KwonNovotny_JMFM_2021}, strong-solution stability \cite{BrezinaFeireislNovotny_SIMA_2020}, Dirichlet conditions \cite{ChaudhuriFeireisl_AA_2022}, stochastic forcing \cite{BreitFeireislHofmanova_CMP_2017}, and rotating bodies \cite{EiterNecasovaOschmann_arXiv_2026}.

To the best of our knowledge, no uniqueness result is available for finite-energy weak solutions of 2--D CNS in the sense of Definition~\ref{def:1.1} unless additional higher regularity of the velocity is assumed. We propose a new approach, namely an automatic regularity--lifting mechanism, and thereby prove the first uniqueness result for finite-energy weak solutions of 2--D CNS in this class without imposing any additional regularity condition on the velocity.

\subsection{Main results}
\begin{definition}[Finite-energy weak solutions]\label{def:1.1}
Fix $0<T<\infty$ and $0<\alpha<1$. Let $\rho_0\in C(\mathbb R^2)$, $0<\underline{\rho}_0\leq\rho_0\leq\overline{\rho}_0<\infty$, with $\lim_{|x|\to\infty}\rho_0(x)=\rho_{\infty}<\infty$, and
$m_0=\rho_0u_0$ with $u_0\in L^2(\mathbb R^2;\mathbb R^2)$.
Let
\[
(\rho,m)\in C([0,T];C^\alpha(\mathbb R^2))
\times C([0,T];L^2(\mathbb R^2;\mathbb R^2)).
\]
Suppose furthermore that
\[
P(\rho)-P(\rho_\infty)\in L^\infty(0,T;L^2(\mathbb R^2)).
\]
We say that $(\rho,m)$ is a finite-energy weak solution of \eqref{1.1}
with initial data $(\rho_0,m_0)$ if there exist constants $0<c_1\leq c_2<\infty$
such that $c_1\leq\rho(t,x)\leq c_2$ on $[0,T]\times\mathbb R^2$
and the following identities hold.
\begin{itemize}
\item For every $\zeta\in C_c^\infty([0,T)\times\mathbb R^2)$,
\begin{equation}\label{1.2}
\int_0^T\int_{\mathbb R^2}
(\rho\partial_t\zeta+m\cdot\nabla\zeta){\rm d}x{\rm d}t
+\int_{\mathbb R^2}\rho_0(x)\zeta(0,x){\rm d}x=0.
\end{equation}
\item For every $\varphi\in C_c^\infty([0,T)\times\mathbb R^2;\mathbb R^2)$,
\begin{equation}\label{1.3}
\begin{aligned}
&\int_0^T\int_{\mathbb R^2}
\left(m\cdot\partial_t\varphi+\rho^{-1}(m\otimes m):\nabla\varphi
+P(\rho)\operatorname{div}\varphi\right){\rm d}x{\rm d}t\\
&\quad+\int_0^T\int_{\mathbb R^2}
\left(\nu^1(\rho^{-1}m)\cdot\Delta\varphi+
\nu^2(\rho^{-1}m)\cdot\nabla\operatorname{div}\varphi\right){\rm d}x{\rm d}t\\
&\quad+\int_{\mathbb R^2}m_0(x)\cdot\varphi(0,x){\rm d}x=0.
\end{aligned}
\end{equation}
\end{itemize}
\end{definition}
\begin{remark}
Since the momentum equation contains the pressure only through its gradient, replacing $P(\rho)$ by $P(\rho)-P(\rho_\infty)$ does not change the equation (see \cite{DanchinMucha_cpam_2023}). The weak formulation is also unchanged due to the fact that
\[
\int_{\mathbb R^2}P(\rho_\infty)\operatorname{div}\varphi\,dx=0.
\]
 We hence make this normalization and keep the same notation $P$. Without loss of generality, we set $P(\rho_\infty)=0$, and the pressure integrability assumption in Definition~\ref{def:1.1} gives $P(\rho)\in L^\infty(0,T;L^2(\mathbb R^2))$.
\end{remark}
\begin{remark}
Since $\rho\geq c_1>0$ and $(\rho,m)\in C_tC_x^\alpha\times C_tL_x^2$, the kinetic energy
\[
E_{\rm kin}(t):=\frac12\int_{\mathbb R^2}\frac{|m(t,x)|^2}{\rho(t,x)}\,{\rm d}x
\]
is finite and continuous on $[0,T]$. Moreover, for the polytropic pressure law $P(\rho)=A\rho^\gamma$, $A>0$, $\gamma>1$, let
\[
H(\rho):=\rho\int_{\rho_\infty}^{\rho}
\frac{P(s)-P(\rho_\infty)}{s^2}\,{\rm d}s.
\]
Since $0<c_1\leq\rho\leq c_2$, we have
\[
0\leq H(\rho)\leq C|\rho-\rho_\infty|^2
\leq C|P(\rho)-P(\rho_\infty)|^2.
\]
It follows from Definition~\ref{def:1.1} that the total mechanical energy is finite for every $t\in[0,T]$,
\[
E(t):=\int_{\mathbb R^2}
\left(\frac{|m|^2}{2\rho}+H(\rho)\right){\rm d}x<\infty.
\]
\end{remark}
\begin{theorem}\label{thm:1.2}
Suppose that
\begin{equation}\label{1.4}
\rho_0\in C(\mathbb R^2),\quad
0<\underline{\rho}_0\leq\rho_0\leq\overline{\rho}_0<\infty,\quad
m_0=\rho_0u_0\in L^2(\mathbb R^2;\mathbb R^2).
\end{equation}
There is at most one finite-energy weak solution as given in Definition~\ref{def:1.1}
with the same initial data $(\rho_0,m_0)$. And every such solution further satisfies
\begin{equation}\label{1.5}
u=\rho^{-1}m\in C([0,T];L^2(\mathbb R^2;\mathbb R^2))
\cap L^2(0,T;H^1(\mathbb R^2;\mathbb R^2)).
\end{equation}
\end{theorem}
\begin{remark}
Let $(\rho_i,m_i)$, $i=1,2$, be two solutions with the same initial data satisfying \eqref{1.4}. Suppose that $\rho_i\in C([0,T];C^\alpha(\mathbb R^2))$ and set
\[
T_*:=\inf\left\{t\in(0,T]:\min_{i=1,2}\inf_{x\in\mathbb R^2}\rho_i(t,x)=0\right\}.
\]
By continuity, $T_*>0$ and $\inf_{[0,S]\times\mathbb R^2}\rho_i>0$ for each $0<S\leq T$ with $S<T_*$. Thus, under the remaining assumptions of Definition~\ref{def:1.1} on $[0,S]$, Theorem~\ref{thm:1.2} gives $(\rho_1,m_1)=(\rho_2,m_2)$ on $[0,S]$, which means that uniqueness holds before the first appearance of vacuum.
\end{remark}
\medskip
\paragraph{\bf Comment} Let us present some comments on the main result.

(i)\textbf{Weak--weak sharp uniqueness for finite-energy weak solutions.}
Theorem~\ref{thm:1.2} proves uniqueness for finite-energy weak solutions defined in Definition~\ref{def:1.1}, where the density is uniformly positive, bounded, and H\"older continuous, and the momentum belongs to $C([0,T];L^2(\mathbb R^2))$.

In particular, we do not impose any additional high--regularity assumptions, nor do we need to rely on the weak--strong uniqueness framework (the relative entropy method, see for \cite{Germain_JMFM_2011,FeireislNovotnySun_IUMJ_2011,FeireislJinNovotny_JMFM_2012,FeireislNovotny_ARMA_2012,JessleJinNovotny_SIMA_2013}). We would show that every finite-energy weak solution satisfies:
\[
u=\rho^{-1}m\in C([0,T];L^2(\mathbb R^2))\cap L^2(0,T;H^1(\mathbb R^2)).
\]
Thus the regularity needed for the uniqueness argument is derived from the equations. Furthermore, Theorem~\ref{thm:1.2} also holds on $\mathbb T^2$ without the far-field conditions on $\rho_0$ and $\rho$ or the $L_t^\infty L_x^2$ assumption on $P(\rho)-P(\rho_\infty)$, since $0<c_1\leq\rho\leq c_2$ implies $P(\rho)\in L^\infty(0,T;L^2(\mathbb T^2))$.

On the other hand, for each $0<\zeta<1$ and $0<\theta<\alpha<1$, Li--Qu--Zhang \cite{LiQuZhang_arXiv_2026} constructed infinitely many singular weak solutions to 1--D CNS on $\mathbb T$ with the same initial data and
\[
(\rho,u)\in C_tC_x^\alpha\times
\left(C_tL_x^{2-\zeta}\cap B_{\infty,1}^{-\theta}\right).
\]
Here $u$ is continuous in time with values in $B_{\infty,1}^{-\theta}(\mathbb T)$. By constant extension in the second spatial variable, one obtains non-uniqueness for 2--D CNS on $\mathbb T^2$. Thus the velocity exponent in the uniqueness threshold $C_tC_x^\alpha\times C_tL_x^2$ of Theorem~\ref{thm:1.2} cannot be lowered in the periodic setting.

Moreover, the space $L^2(\mathbb R^2)$ is critical for the velocity under the parabolic scaling of the viscous terms. For any $\lambda>0$ and $0\leq t\leq T/\lambda^2$, we obtain by a change of variables that
\[
u_\lambda(t,x)=\lambda u(\lambda^2t,\lambda x),\quad
\|u_\lambda(t)\|_{L^2(\mathbb R^2)}
=\|u(\lambda^2t)\|_{L^2(\mathbb R^2)}.
\]

(ii)\textbf{Automatic regularity--lifting mechanism.} We present a different framework for studying finite-energy weak solutions to compressible viscous fluid models. Namely, we exploit the structure of the equations to establish an automatic regularity--lifting mechanism for solutions of low regularity.

The proof first uses the spatial H\"older regularity of $\rho$ to obtain the local kinetic-energy estimate
\[
\int_{t-r^2}^{t}\int_{B_r(x)}|u(\tau,y)|^2\,{\rm d}y\,{\rm d}\tau
\leq C r^{2+\frac{\alpha}{4+\alpha}}.
\]
Next, we further prove the parabolic Sobolev estimates, which yields that $\nabla u\in L^2(0,T;L^2(\mathbb R^2))$. Furthermore, we show the Campanato--type estimates and give
\[
\|\nabla u(t)\|_{L^\infty(\mathbb R^2)}
\leq C\left(1+t^{-1+\frac{\alpha}{4(4+\alpha)}}\right).
\]
This temporally integrable bound permits the construction of the generalized Lagrangian flow, and classical energy estimates then yields uniqueness.

\medskip
\paragraph{\bf Main difficulties.}Here, we show the main difficulties caused by the structure of the viscous compressible
models and the method that we use to deal with these difficulties.

(i)\textbf{Recovering the energy regularity.}
The initial distributional formulation does not justify testing the momentum equation by $u$, since $\nabla u$ is not assumed to have enough regularity. The local kinetic-energy estimate and parabolic estimates recover the needed dissipation directly from the equations, without adding an energy inequality as a hypothesis.

(ii)\textbf{Obtaining the spatial regularity for the flow.}
The regularity $ u\in L^2(0,T;H^1(\mathbb R^2))$ alone does not provide the spatial Lipschitz control required for the Lagrangian argument. Therefore, we need to rely on the Campanato--type estimates to further improve  $\nabla u\in L^2(0,T;L^2(\mathbb R^2))$ to $\nabla u\in L^1(0,T;L^{\infty}(\mathbb R^2))$. This supplies the flow regularity and allows the difference estimate to close.

\medskip
\paragraph{\bf Possible extensions to other compressible fluid systems.}
The same strategy may apply to compressible magnetohydrodynamics (MHD) and compressible micropolar models. In MHD, the argument would require corresponding estimates for the magnetic field and its stress in the momentum equation. For micropolar models, one would need to control the microrotational angular momentum and its coupling with the velocity. If these additional terms permit analogous regularity lifting and Campanato estimates, and the resulting Lagrangian-flow difference estimate can be closed, the method may yield uniqueness in the corresponding weak solution classes. See Section~\ref{sec:4} for further discussion.

\medskip
\paragraph{\bf Organization}
The paper is organized as follows. In Section \ref{sec:2}, we present the automatic regularity--lifting mechanism, which plays a crucial role in the subsequent proof of Theorem \ref{thm:1.2}. In Section \ref{sec:3}, with the help of automatic regularity--lifting mechanism and Campanato--type estimate, we use the generalized Lagrangian flow and energy estimate to prove Theorem \ref{thm:1.2}. In Section \ref{sec:4}, we summarize and discuss in detail the core principle and ideas of the automatic regularity--lifting mechanism, and explain that this method can be generalized to several other compressible viscous fluid models.
\medskip

\section{Automatic regularity--lifting}\label{sec:2}
Since the finite-energy weak solutions defined in Definition \ref{def:1.1} do not have enough regularity to overcome the lack of compactness of the nonlinear terms. We first prove the following automatic regularity--lifting mechanism, which plays a crucial role in the proof of Theorem \ref{thm:1.2}.
\begin{proposition}[Regularity lifting]\label{prop:2.1}Under the assumptions of Theorem \ref{thm:1.2}, let $(\rho,m)$ be any finite-energy weak solution to 2--D CNS \eqref{1.1} defined as Definition~\ref{def:1.1}. Then it holds that
\begin{equation}\label{2.1}
\rho^{-1}m\in L^2(0,T;H^1(\mathbb R^2;\mathbb R^2)).
\end{equation}
\end{proposition}

To prove Proposition \ref{prop:2.1}, we need more refined energy estimates to avoid the loss of regularity. We observe that the additional regularity of density $\rho\in C_tC^{\alpha}_x$ can help the kinetic energy gain better regularity, thereby allowing us to establish the following local kinetic energy estimate.
\begin{lemma}
\label{lem:2.2}
Let $(\rho,m)$ be a finite-energy weak solution to 2--D CNS \eqref{1.1} defined as Definition~\ref{def:1.1}. Then there exist constants $C,r_0>0$ independent of $r,t_0$ and $x_0$, such
that for every $x_0\in\mathbb R^2$, $0<r\leq r_0$, and
$0\leq t_0-r^2<t_0\leq T$, it holds that
\begin{equation}
\int_{t_0-r^2}^{t_0}\int_{B_r(x_0)}
|u(t,x)|^2{\rm d}x{\rm d}t
\leq C r^{2+\frac{\alpha}{4+\alpha}}.
\label{2.2}
\end{equation}
Here $B_r(x_0)=\{x\in\mathbb R^2:
\operatorname{dist}_{\mathbb R^2}(x,x_0)<r\}$.
Furthermore, for any $t_0\in\mathbb R$, the same estimate holds on
$( (t_0-r^2,t_0)\cap(0,T))\times B_r(x_0)$.
\end{lemma}

\begin{proof}
To begin with, we consider the local estimate of the density. Note the fact that $\rho\geq c_1$, it follows that
\[
\sup_{0\leq t\leq T}\|u(t)\|_{L^2(\mathbb R^2)}
\leq c_1^{-1}\sup_{0\leq t\leq T}\|m(t)\|_{L^2(\mathbb R^2)}<\infty.
\]
Let $\eta_\ell$ be
$\ell^{-2}\eta(\cdot/\ell)$, where
$0\leq\eta\in C_c^\infty(B_1(0))$ is a cut-off function and satisfies
\[
\int_{\mathbb{R}^2}\eta(x){\rm d}x=1.
\]

By the spatial H\"older continuity of $\rho$, we have
\begin{equation}\label{2.3}
\left|\rho(t,x)-(\eta_\ell*\rho(t))(x)\right|
\leq[\rho(t)]_{C^\alpha(\mathbb R^2)}
\int_{\mathbb R^2}\eta(y)\ell^\alpha|y|^\alpha{\rm d}y
\leq C\ell^\alpha.
\end{equation}
On the other hand, taking into account the continuity equation $\eqref{1.1}_1$ and using Cauchy--Schwarz inequality we obtain
\begin{align}
&|(\eta_\ell*\rho(t))(x)-(\eta_\ell*\rho(s))(x)|\notag\\
&=\left|\int_s^t\int_{\mathbb R^2}
\nabla\eta_\ell(x-y)\cdot m(\tau,y){\rm d}y{\rm d}\tau\right|\notag\\
&\leq\|\nabla\eta_\ell\|_{L^2(\mathbb R^2)}
\int_s^t\|m(\tau)\|_{L^2(\mathbb R^2)}{\rm d}\tau\label{2.4}\\
&\leq|t-s|\|\nabla\eta_\ell\|_{L^2(\mathbb R^2)}
\sup_{0\leq\tau\leq T}\|m(\tau)\|_{L^2(\mathbb R^2)}\notag\\
&\leq C|t-s|\ell^{-2},\notag
\end{align}
where we also use the fact that
\[
\|\nabla\eta_\ell\|_{L^2(\mathbb R^2)}
=\ell^{-2}\|\nabla\eta\|_{L^2(\mathbb R^2)},\quad\text{ for small }\ell.
\]
Furthermore, combining \eqref{2.3} and \eqref{2.4} altogether, we have
\begin{equation}\label{2.5}
\|\rho(t)-\rho(s)\|_{L^\infty(\mathbb R^2)}
\leq C(\ell^\alpha+|t-s|\ell^{-2}).
\end{equation}
Then taking $\ell=|t-s|^{1/(2+\alpha)}$ for small $|t-s|$ and using
$\rho\leq c_2$ in \eqref{2.5}, one has
\begin{equation}\label{2.6}
\|\rho(t)-\rho(s)\|_{L^\infty(\mathbb R^2)}
\leq C|t-s|^{\frac{\alpha}{2+\alpha}}.
\end{equation}

Consequently, combining \eqref{2.3}--\eqref{2.6} and using triangle inequality, we have
\begin{equation}\label{2.7}
\begin{aligned}
|\rho(t,x)-\rho(s,y)|
&\leq|\rho(t,x)-\rho(t,y)|+|\rho(t,y)-\rho(s,y)|\\
&\leq[\rho(t)]_{C^\alpha(\mathbb R^2)}\operatorname{dist}_{\mathbb R^2}(x,y)^\alpha+\|\rho(t)-\rho(s)\|_{L^\infty(\mathbb R^2)}\\
&\leq C\left(\operatorname{dist}_{\mathbb R^2}(x,y)^\alpha+|t-s|^{\frac{\alpha}{2+\alpha}}\right).
\end{aligned}
\end{equation}
Similarly, we also have the same estimates for $\rho^{-1}$ and $P(\rho)$ as follows:
\begin{equation}\label{2.8}
\begin{aligned}
|\rho(t,x)^{-1}-\rho(s,y)^{-1}|
&\leq c_1^{-2}|\rho(t,x)-\rho(s,y)|,\\
|P(\rho(t,x))-P(\rho(s,y))|
&\leq\operatorname{Lip}_{[c_1,c_2]}(P)
|\rho(t,x)-\rho(s,y)|,
\end{aligned}
\end{equation}
where ${\rm Lip}_{[c_1,c_2]}$ is a constant independent of $x,y,t$ and $s$.

Next, we construct suitable test functions. We start with the functions of the spatial variable.

We pick cut-off function $0\leq\zeta\in C_c^\infty(B_{3/2}(0))$ with $\zeta\big|_{x\in B_1(0)}=1$ and $0\leq\psi\in
C_c^\infty(B_2(0)\setminus\overline{B_{3/2}(0)})$ with $\int_{\mathbb{R}^2}\psi(x){\rm d}x=1$. Then for fixed $0<r<R<1$, Set
\[
\begin{aligned}
\phi(x):=&\zeta\left(\frac{x-x_0}{R}\right)
\sqrt{r^2+|x-x_0|^2}\\
&-R^{-2}\psi\left(\frac{x-x_0}{R}\right)
\int_{B_{2R}(x_0)}\zeta\left(\frac{y-x_0}{R}\right)
\sqrt{r^2+|y-x_0|^2}{\rm d}y.
\end{aligned}
\]
Furthermore, note the fact that
\[
R^{-2}\int_{B_{2R}(x_0)}\psi\left(\frac{x-x_0}{R}\right){\rm d}x=1,
\]
one can check that $\phi$ is mean-free on $\mathbb{R}^2$ by a direct calculation.

For $\widetilde{x}=x-x_0$, by a direct calculation, we have
\begin{equation}\label{2.9}
\begin{aligned}
\nabla^2\phi(x)
=&\zeta\left(\frac{\widetilde{x}}R\right)
\left(\frac{I}{\sqrt{r^2+|\widetilde{x}|^2}}
-\frac{\widetilde{x}\otimes\widetilde{x}}{(r^2+|\widetilde{x}|^2)^{3/2}}\right)\\
&+\frac1R\left[
\nabla\zeta\left(\frac{\widetilde{x}}{R}\right)\otimes
\frac{\widetilde{x}}{{\sqrt{r^2+|\widetilde{x}|^2}}}
+\frac{\widetilde{x}}{{\sqrt{r^2+|\widetilde{x}|^2}}}\otimes
\nabla\zeta\left(\frac{\widetilde{x}}{R}\right)\right]\\
&+\frac{\sqrt{r^2+|\widetilde{x}|^2}}{R^2}
\nabla^2\zeta\left(\frac{\widetilde{x}}{R}\right)\\
&-\frac1{R^4}\nabla^2\psi\left(\frac{\widetilde{x}}{R}\right)
\int_{B_{2R}(x_0)}
\zeta\left(\frac{y-x_0}{R}\right)
\sqrt{r^2+|y-x_0|^2}{\rm d}y.
\end{aligned}
\end{equation}
On one hand, for the case $|\widetilde{x}|<R$, \eqref{2.9} reduces to
\[
\nabla^2\phi(x)
=\frac{I}{\sqrt{r^2+|\widetilde{x}|^2}}
-\frac{\widetilde{x}\otimes\widetilde{x}}{(r^2+|\widetilde{x}|^2)^{3/2}}.
\]
We still need to consider $R\leq|\widetilde{x}|\leq 2R$. Note the fact that
\[
\sqrt{r^2+|\widetilde{x}|^2}\geq R,\quad
\sqrt{r^2+|\widetilde{x}|^2}\leq\sqrt5 R,\quad
\left|\frac{\widetilde{x}}{{\sqrt{r^2+|\widetilde{x}|^2}}}\right|\leq1,
\]
and
\[
\begin{aligned}
\left|\int_{B_{2R}(x_0)}
\zeta\left(\frac{y-x_0}{R}\right)
\sqrt{r^2+|y-x_0|^2}{\rm d}y
\right|
&\leq|B_{2R}(x_0)|\sqrt{r^2+4R^2}\\
&\leq CR^3,
\end{aligned}
\]
we have
\[
\|\nabla^2\phi(x)\|
\leq C\left(
\frac1R+\frac1R+\frac{R}{R^2}+\frac{R^3}{R^4}
\right)\leq\frac C R.
\]
Consequently, we have that for every,
$\xi\in\mathbb R^2$,
\begin{equation}\label{2.10}
\begin{aligned}
\xi^T \nabla^2\phi(x)\xi&\geq\frac{c}{r}|\xi|^2
&&\text{for every }x\in B_r(x_0),\\
\xi^T \nabla^2\phi(x)\xi&\geq-\frac{C}{R}|\xi|^2
&&\text{for every }x\in\mathbb R^2.
\end{aligned}
\end{equation}

Next, we consider the integral estimates. Taking the trace of \eqref{2.9} on $B_R(x_0)$ and then differentiate it, it follows that
\[
\begin{aligned}
&\Delta\phi(x)=\frac{2r^2+|\widetilde{x}|^2}{(r^2+|\widetilde{x}|^2)^{3/2}},
\quad|\Delta\phi(x)|\leq\frac{C}{r+|\widetilde{x}|},\\
&\nabla\Delta\phi(x)=-\frac{(4r^2+|\widetilde{x}|^2)\widetilde{x}}{(r^2+|\widetilde{x}|^2)^{5/2}},
\quad|\nabla\Delta\phi(x)|\leq\frac{C}{(r+|\widetilde{x}|)^2}.
\end{aligned}
\]
Furthermore, we have
\begin{equation}\label{2.11}
\begin{aligned}
&\int_{\mathbb R^2}|\phi(x)|{\rm d}x
\leq CR^3,\\
&\int_{\mathbb R^2}|\Delta\phi(x)|{\rm d}x
\leq C\int_0^R\frac{s}{r+s}{\rm d}s+CR
\leq CR,\\
&\int_{\mathbb R^2}|\nabla\Delta\phi(x)|^2{\rm d}x
\leq C\int_0^R\frac{s}{(r+s)^4}{\rm d}s+\frac{C}{R^2}\\
&\qquad\qquad\qquad\quad=Cr^{-2}\int_0^{R/r}\frac{v}{(1+v)^4}{\rm d}v+\frac{C}{R^2}\leq Cr^{-2},
\end{aligned}
\end{equation}
where we use the fact that $r<R$ in the last inequality.

Now we are in the stage to construct the function of the temporal variable. Assume that $[t_0-2r^2,t_0+r^2]\subset[0,T]$, and then choose a temporal cut-off function $\chi_0\in C_c^\infty((-2,1))$
with $0\leq\chi_0\leq1$ and $\chi_0\big|_{t\in[-1,0]}=1$. Then we define that
\[
\chi(t):=\chi_0\left(\frac{t-t_0}{r^2}\right).
\]
By a direct calculation, one has
\begin{subequations}\label{2.12}
\begin{equation}\label{2.12a}
\|\chi'\|_{L^\infty(0,T)}\leq Cr^{-2},\quad
\|\chi''\|_{L^\infty(0,T)}\leq Cr^{-4},
\end{equation}
and
\begin{equation}\label{2.12b}
\int_0^T|\chi(t)|{\rm d}t\leq Cr^2,\quad
\int_0^T|\chi'(t)|{\rm d}t\leq C,\quad
\int_0^T|\chi''(t)|{\rm d}t\leq Cr^{-2}.
\end{equation}
\end{subequations}

Next, we can use the space-time test function $\chi(t)\phi(x)$ to test \eqref{1.1}. More precisely, testing the continuity equation $\eqref{1.1}_1$ by $\chi'\phi$ gives
\[
\int_0^T\int_{\mathbb R^2}\chi'm\cdot\nabla\phi{\rm d}x{\rm d}t
=-\int_0^T\int_{\mathbb R^2}\chi''\rho\phi{\rm d}x{\rm d}t.
\]
And testing the momentum equation $\eqref{1.1}_2$ by $\chi\nabla\phi$, we obtain
\[
\begin{aligned}
&\int_0^T\int_{\mathbb R^2}
\chi\rho(u\otimes u):\nabla^2\phi{\rm d}x{\rm d}t\\
&=\int_0^T\int_{\mathbb R^2}
\bigl(\chi''\rho\phi-\chi P(\rho)\Delta\phi\bigr){\rm d}x{\rm d}t
-(\nu^1+\nu^2)\int_0^T\int_{\mathbb R^2}
\chi u\cdot\nabla\Delta\phi{\rm d}x{\rm d}t,
\end{aligned}
\]
where we also use the fact that $\Delta\nabla\phi=\nabla\operatorname{div}\nabla\phi
 =\nabla\Delta\phi$.

We first focus on the most crucial convection term. By \eqref{2.10} and the fact that
$\operatorname{supp}\phi\subset B_{2R}(x_0)$,
\begin{equation}\label{2.13}
\begin{aligned}
(u\otimes u):\nabla^2\phi\geq\frac{c}{r}|u|^2\mathbf1_{B_r(x_0)}
-\frac{C}{R}|u|^2\mathbf1_{B_{2R}(x_0)}.
\end{aligned}
\end{equation}
Next, multiplying by $\chi\rho$ and integrating by parts, and using $\chi\big|_{t\in[t_0-r^2,t_0]}=1$, we obtain
\begin{equation}\label{2.14}
\begin{aligned}
\frac{c c_1}{r}
\int_{t_0-r^2}^{t_0}\int_{B_r(x_0)}|u(t,x)|^2{\rm d}x{\rm d}t
&\leq I_1+I_2+I_3+I_4,
\end{aligned}
\end{equation}
where
\begin{equation}\label{2.15}
\begin{aligned}
I_1&:=\left|\int_0^T\int_{\mathbb R^2}
\chi''\rho\phi{\rm d}x{\rm d}t\right|,\\
I_2&:=\left|\int_0^T\int_{\mathbb R^2}
\chi P(\rho)\Delta\phi{\rm d}x{\rm d}t\right|,\\
I_3&:=\left(\nu^1+\nu^2\right)
\left|\int_0^T\int_{\mathbb R^2}
\chi u\cdot\nabla\Delta\phi{\rm d}x{\rm d}t\right|,\\
I_4&:=\frac{C}{R}\int_0^T\int_{B_{2R}(x_0)}
\chi\rho|u|^2{\rm d}x{\rm d}t.
\end{aligned}
\end{equation}

We now estimate \eqref{2.15} term by term. Using \eqref{2.7},
\eqref{2.11}, and
\eqref{2.12b}, we obtain
\begin{equation}\label{2.16}
\begin{aligned}
I_1&=\left|\int_0^T\int_{B_{2R}(x_0)}
\chi''(t)[\rho(t,x)-\rho(t,x_0)]\phi(x){\rm d}x{\rm d}t\right|\\
&\leq CR^\alpha\int_0^T|\chi''(t)|{\rm d}t
\int_{B_{2R}(x_0)}|\phi(x)|{\rm d}x
\leq Cr^{-2}R^{3+\alpha},
\end{aligned}
\end{equation}
where we use that $\phi$ is mean-free on $\mathbb{R}^2$.

Similarly, applying \eqref{2.7}--\eqref{2.8}, \eqref{2.11}, and \eqref{2.12b}, we obtain
\begin{equation}\label{2.17}
\begin{aligned}
I_2
&=\left|\int_0^T\int_{B_{2R}(x_0)}
\chi(t)[P(\rho(t,x))-P(\rho(t,x_0))]\Delta\phi(x){\rm d}x{\rm d}t\right|\\
&\leq CR^\alpha
\left(\int_0^T|\chi(t)|{\rm d}t\right)
\left(\int_{B_{2R}(x_0)}|\Delta\phi(x)|{\rm d}x\right)\\
&\leq Cr^2R^{1+\alpha},
\end{aligned}
\end{equation}
where we also use $\Delta\phi$ is mean-free on $\mathbb{R}^2$.

In order to estimate the viscous term $I_3$, we first decompose the velocity as
\[
u(t,x)=\rho(t_0,x_0)^{-1}m(t,x)
+[\rho(t,x)^{-1}-\rho(t_0,x_0)^{-1}]m(t,x),
\]
which further gives that
\begin{equation}\label{2.18}
\begin{aligned}
I_3
&=\left(\nu^1+\nu^2\right)
\left|\int_0^T\int_{\mathbb R^2}
\chi(t)\rho(t,x)^{-1}m(t,x)\cdot\nabla\Delta\phi(x){\rm d}x{\rm d}t\right|\\
&\leq\left(\nu^1+\nu^2\right)\rho(t_0,x_0)^{-1}
\left|\int_0^T\int_{\mathbb R^2}
\chi(t)m(t,x)\cdot\nabla\Delta\phi(x){\rm d}x{\rm d}t\right|\\
&\quad+\left(\nu^1+\nu^2\right)
\left|\int_0^T\int_{\mathbb R^2}
\chi(t)\bigl(\rho(t,x)^{-1}-\rho(t_0,x_0)^{-1}\bigr)
m(t,x)\cdot\nabla\Delta\phi(x){\rm d}x{\rm d}t\right|\\
&=:I_{31}+I_{32}.
\end{aligned}
\end{equation}

We first deal with $I_{31}$. Testing $\eqref{1.1}_1$ by $\Delta\phi$, we have
\begin{equation}\label{2.19}
\frac{{\rm d}}{{\rm d}t}\int_{\mathbb R^2}\rho(t,x)\Delta\phi(x){\rm d}x
=\int_{\mathbb R^2}m(t,x)\cdot\nabla\Delta\phi(x){\rm d}x,
\end{equation}
which yields that
\begin{equation}\label{2.20}
\begin{aligned}
&\int_0^T\int_{\mathbb R^2}
\chi(t)m(t,x)\cdot\nabla\Delta\phi(x){\rm d}x{\rm d}t\\
&\quad=-\int_0^T\int_{B_{2R}(x_0)}
\chi'(t)[\rho(t,x)-\rho(t,x_0)]\Delta\phi(x){\rm d}x{\rm d}t.
\end{aligned}
\end{equation}
Plugging \eqref{2.7},
\eqref{2.11}, and
\eqref{2.12b} into
\eqref{2.20}, it follows that
\begin{equation}\label{2.21}
\begin{aligned}
I_{31}&\leq C\left|\int_0^T\int_{\mathbb R^2}
\chi(t)m(t,x)\cdot\nabla\Delta\phi(x){\rm d}x{\rm d}t\right|\\
&=C\left|-\int_0^T\chi'(t)
\int_{B_{2R}(x_0)}
\bigl(\rho(t,x)-\rho(t,x_0)\bigr)\Delta\phi(x){\rm d}x{\rm d}t\right|\\
&\leq C\int_0^T|\chi'(t)|
\int_{B_{2R}(x_0)}
|\rho(t,x)-\rho(t,x_0)||\Delta\phi(x)|{\rm d}x{\rm d}t\\
&\leq C R^\alpha
\left(\int_0^T|\chi'(t)|{\rm d}t\right)
\left(\int_{B_{2R}(x_0)}|\Delta\phi(x)|{\rm d}x\right)\\
&\leq C R^{1+\alpha}.
\end{aligned}
\end{equation}

We then consider $I_{32}$. Applying
\eqref{2.7} and
\eqref{2.8}, we obtain
\begin{equation}\label{2.22}
|\rho(t,x)^{-1}-\rho(t_0,x_0)^{-1}|
\leq C\left(R^\alpha+r^{\frac{2\alpha}{2+\alpha}}\right),\quad(t,x)\in\operatorname{supp}\chi\times B_{2R}(x_0).
\end{equation}
Next, by using Cauchy--Schwarz inequality, \eqref{2.11},
\eqref{2.12b}, we have
\begin{equation}\label{2.23}
\begin{aligned}
I_{32}&\leq C
\left|\int_0^T\int_{\mathbb R^2}
\chi(t)[\rho(t,x)^{-1}-\rho(t_0,x_0)^{-1}]
m(t,x)\cdot\nabla\Delta\phi(x){\rm d}x{\rm d}t\right|\\
&\quad\leq C\left(R^\alpha+r^{\frac{2\alpha}{2+\alpha}}\right)
\int_0^T|\chi(t)|
\|m(t)\|_{L^2(\mathbb R^2)}
\|\nabla\Delta\phi\|_{L^2(\mathbb R^2)}{\rm d}t\\
&\quad\leq Cr\left(R^\alpha+r^{\frac{2\alpha}{2+\alpha}}\right).
\end{aligned}
\end{equation}
Plugging \eqref{2.21} and
\eqref{2.23} into \eqref{2.18}, we obtain
\begin{equation}\label{2.24}
I_3\leq C\left(
R^{1+\alpha}
+r\left(R^\alpha+r^{\frac{2\alpha}{2+\alpha}}\right)
\right).
\end{equation}
Finally, by $\rho\leq c_2$ and \eqref{2.12b}, we have
\begin{equation}\label{2.25}
I_4\leq\frac{Cr^2}{R}
\sup_{0\leq t\leq T}\|u(t)\|_{L^2(\mathbb R^2)}^2
\leq\frac{Cr^2}{R}.
\end{equation}

Substituting \eqref{2.16}, \eqref{2.17}, \eqref{2.24}, and
\eqref{2.25} into \eqref{2.14}, we obtain
\begin{equation}\label{2.26}
\begin{aligned}
\int_{t_0-r^2}^{t_0}\int_{B_r(x_0)}|u(t,x)|^2{\rm d}x{\rm d}t
\leq Cr\left(\frac{r^2}{R}
+\frac{R^{3+\alpha}}{r^2}
+r^2R^{1+\alpha}
+R^{1+\alpha}+r
\left(R^\alpha+r^{\frac{2\alpha}{2+\alpha}}\right)
\right).
\end{aligned}
\end{equation}
In particular, we choose
$R^{4+\alpha}=r^4$. Thus $r<R=r^{4/(4+\alpha)}$ for $r<1$,
and
\[
\begin{aligned}
&\frac{r^3}{R}=\frac{R^{3+\alpha}}{r}
=r^{2+\frac{\alpha}{4+\alpha}},\quad
rR^{1+\alpha}=r^{2+\frac{3\alpha}{4+\alpha}},\quad r^2R^\alpha=r^{2+\frac{4\alpha}{4+\alpha}}.
\end{aligned}
\]
Since $r^2\leq1$ and $2\alpha/(2+\alpha)>\alpha/(4+\alpha)$,
each term in \eqref{2.26} is at most
$Cr^{2+\alpha/(4+\alpha)}$ and further gives that
\begin{equation}\label{2.27}
\int_{t_0-r^2}^{t_0}\int_{B_r(x_0)}|u(t,x)|^2{\rm d}x{\rm d}t
\leq Cr^{2+\frac{\alpha}{4+\alpha}}.
\end{equation}

We also need to further treat the case where the parabolic cylinder meet the endpoints of $[0,T]$. To begin with, we take $r_0$ small enough that $8r_0^2<T$ and concern the time interval $(0,2r^2)$. We define
\[
S_j:=\left(\frac{2\cdot3^{j+1}r^2}{4^{j+1}},\frac{2\cdot3^{j}r^2}{4^{j}}\right),\quad j=0,1,2,\cdots.
\]
One can easily verify that $\{S_j\}_{j=0}^{\infty}$ are pairwise disjoint and cover $(0,2r^2)$ up to a countable set of points. And, since the fact that $8r^2<T$, we have
\[
\frac{2\cdot3^{j}r^2}{4^{j}}+\frac{1}{4}\cdot\frac{2\cdot3^{j}r^2}{4^{j}}<T.
\]

Next, we construct a finite open cover of $B_r(x_0)$ as follows
\[
B_r(x_0)\subset\bigcup_{k=1}^{N_j}B_{\frac{r}{\sqrt{2}}\left(\frac{3}{4}\right)^{j/2}}(y_{j,k}),
\]
where the number of balls $N_j$ is bounded by
\[
N_j\leq C\left(1+\frac{r}{\sqrt{|S_j|}}\right)^2
\leq C\frac{r^2}{|S_j|}
=2C\left(\frac43\right)^j.
\]

By using \eqref{2.27} on $S_j\times B_{\frac{r}{\sqrt{2}}\left(\frac{3}{4}\right)^{j/2}}(y_{j,k})$, we have
\[
\begin{aligned}
\int_0^{2r^2}\int_{B_r(x_0)}|u(t,x)|^2{\rm d}x{\rm d}t
&=\sum_{j=0}^{\infty}
\int_{\frac32r^2(\frac34)^j}^{2r^2(\frac34)^j}\int_{B_r(x_0)}|u(t,x)|^2{\rm d}x{\rm d}t\\
&\leq\sum_{j=0}^{\infty}\sum_{k=1}^{N_j}
\int_{\frac32r^2(\frac34)^j}^{2r^2(\frac34)^j}\int_{B_{\frac r{\sqrt2}(\frac34)^{j/2}}(y_{j,k})}
|u(t,x)|^2{\rm d}x{\rm d}t\\
&\leq C\sum_{j=0}^{\infty}
N_j\left[\frac r{\sqrt2}\left(\frac34\right)^{j/2}\right]^{2+\frac{\alpha}{4+\alpha}}\\
&\leq C2^{-\frac{\alpha}{2(4+\alpha)}}r^{2+\frac{\alpha}{4+\alpha}}
\sum_{j=0}^{\infty}
\left(\frac34\right)^{\frac{j\alpha}{2(4+\alpha)}}\\
&=\frac{C2^{-\frac{\alpha}{2(4+\alpha)}}r^{2+\frac{\alpha}{4+\alpha}}}
{1-\left(\frac34\right)^{\frac{\alpha}{2(4+\alpha)}}}\\
&\leq Cr^{2+\frac{\alpha}{4+\alpha}}.
\end{aligned}
\]
For the interval $(T-2r^2,T)$, use the reflected intervals $T-S_j=(T-4|S_j|,T-3|S_j|)$ and the same spatial cover. The time interval required in \eqref{2.27} for each such cylinder is $[T-5|S_j|,T-2|S_j|]\subset[0,T]$, since $|S_j|\leq r^2/2$ and $8r_0^2<T$. The same summation gives the bound on $(T-2r^2,T)$. Every nonempty truncated interval in the statement either satisfies the interior cutoff condition or is contained in $(0,2r^2)$ or $(T-2r^2,T)$ up to endpoints. Now we have completed the proof of Lemma \ref{lem:2.2}.
\end{proof}

In order to use backward parabolic test functions $\varphi$ (to be chosen later) legitimately in the proof of Theorem \ref{thm:1.2}, we must control the transport terms $(m\cdot\nabla)\varphi$. Therefore, we further establish the following parabolic Sobolev estimate.

\begin{lemma}\label{lem:2.3}
Under the assumptions of Lemma~\ref{lem:2.2},
for $1-\alpha/[2(4+\alpha)]<s<1$, there exists a constant $C>0$ such that for
$g\in C_c^\infty(\mathbb R\times\mathbb R^2)$,  it holds
\begin{equation}\label{2.28}
\left(\int_0^T\int_{\mathbb R^2}|u|^2|g|^2{\rm d}x{\rm d}t\right)^{1/2}
\leq C\|g\|_{\mathcal H^s(\mathbb R\times\mathbb R^2)},
\end{equation}
where
\[
\|g\|_{\mathcal H^s(\mathbb R\times\mathbb R^2)}^2
=\frac{1}{(2\pi)^3}\int_{\mathbb R^2}\int_{\mathbb R}
(1+\tau^2+|k|^4)^{s/2}|\widehat g(\tau,k)|^2{\rm d}\tau{\rm d}k.
\]
\end{lemma}

\begin{proof}
For any $z=(t,x)\in[0,T]\times\mathbb R^2$ and $z'=(t',x')$, define
$d(z,z'):=\max\{|t-t'|^{1/2},\operatorname{dist}_{\mathbb R^2}(x,x')\}$. And the using Lemma \ref{lem:2.2}, we obtain
\begin{equation}\label{2.29}
\int_{\{z'\in(0,T)\times\mathbb R^2:{\rm d}(z,z')<r\}}
|u(t',x')|^2{\rm d}x'{\rm d}t'\leq Cr^{2+\frac{\alpha}{4+\alpha}},
\quad0<r\leq r_0,
\end{equation}
for some $r_0>0$.

Let $\mathcal K_s$ be the convolution kernel of the multiplier
$(1+\tau^2+|k|^4)^{-s/2}$:
\[
\widehat{\mathcal K_s}(\tau,k)
:=\bigl(1+\tau^2+|k|^4\bigr)^{-s/2},
\quad(\tau,k)\in\mathbb R\times\mathbb R^2.
\]
We first need to prove that such a definition makes sense. By using the Gamma function we have
\begin{equation}\label{2.30}
(1+\tau^2+|k|^4)^{-s/2}
=\frac{1}{\Gamma(s/2)}\int_0^\infty\lambda^{s/2-1}e^{-\lambda}
e^{-\lambda\tau^2}e^{-\lambda|k|^4}{\rm d}\lambda.
\end{equation}

Note that
\begin{equation}\label{2.31}
\mathcal F^{-1}_t\left(e^{-\lambda\tau^2}\right)(t)
=(4\pi\lambda)^{-1/2}e^{-t^2/(4\lambda)},
\end{equation}
where $\mathcal F_t$ is the temporal Fourier transform. Then we consider the spatial kernel, by Fourier inversion and scaling, we have
\begin{equation}\label{2.32}
\frac{1}{(2\pi)^2}\int_{\mathbb R^2}e^{-\lambda|k|^4+ik\cdot x}{\rm d}k
=\lambda^{-1/2}G\left(\frac{x}{\lambda^{1/4}}\right),
\end{equation}
where
\[
G(y)=\frac{1}{(2\pi)^2}\int_{\mathbb R^2}e^{-|\xi|^4+iy\cdot\xi}{\rm d}\xi.
\]
Plugging \eqref{2.31} and \eqref{2.32} into \eqref{2.30}, we have
\begin{equation}\label{2.33}
\mathcal K_s(t,x)
=\frac{1}{\Gamma(s/2)}
\int_0^\infty
\lambda^{s/2-1}e^{-\lambda}
(4\pi\lambda)^{-1/2}e^{-t^2/(4\lambda)}
\lambda^{-1/2}G\left(\frac{x}{\lambda^{1/4}}\right){\rm d}\lambda.
\end{equation}

Since $G$ is a Schwartz function, we have
\begin{equation}\label{2.34}
\begin{aligned}
\left|G\left(\frac{x}{\lambda^{1/4}}\right)\right|
&\leq C_N\left(1+\frac{|x|}{\lambda^{1/4}}\right)^{-N},
\quad x\in\mathbb R^2,\quad\lambda>0.
\end{aligned}
\end{equation}
On the other hand, we also have
\begin{equation}\label{2.35}
\int_{\mathbb R}\left|(4\pi\lambda)^{-1/2}e^{-t^2/(4\lambda)}\right|{\rm d}t
=(4\pi\lambda)^{-1/2}2\sqrt{\lambda}
\int_{\mathbb R}e^{-y^2}{\rm d}y
=1,
\end{equation}
and
\begin{equation}\label{2.36}
\begin{aligned}
\int_{\mathbb R^2}\left|\lambda^{-1/2}G\left(\frac{x}{\lambda^{1/4}}\right)\right|{\rm d}x
&=\lambda^{-1/2}\lambda^{1/2}
\int_{\mathbb R^2}|G(y)|{\rm d}y
=\|G\|_{L^1(\mathbb R^2)}.
\end{aligned}
\end{equation}
Thus, combining \eqref{2.33}--\eqref{2.36} altogether, we have that $\mathcal K_s\in L^1(\mathbb R\times\mathbb R^2)$. More precisely,
\begin{equation}\label{2.37}
\begin{aligned}
\|\mathcal K_s\|_{L^1(\mathbb R\times\mathbb R^2)}
&\leq\frac{1}{\Gamma(s/2)}
\int_0^\infty\lambda^{s/2-1}e^{-\lambda}
\left(\int_{\mathbb R}
(4\pi\lambda)^{-1/2}e^{-t^2/(4\lambda)}{\rm d}t\right)\\
&\qquad\times\left(\int_{\mathbb R^2}
\left|\lambda^{-1/2}G\left(\frac{x}{\lambda^{1/4}}\right)\right|{\rm d}x\right)
{\rm d}\lambda\\
&\leq\frac{\|G\|_{L^1(\mathbb R^2)}}{\Gamma(s/2)}
\int_0^\infty\lambda^{s/2-1}e^{-\lambda}{\rm d}\lambda
=\|G\|_{L^1(\mathbb R^2)}<\infty,
\end{aligned}
\end{equation}
which ensures that $\mathcal{K}_s$ makes sense.

Furthermore, we make direct use of \eqref{2.33} to derive the pointwise estimate as follows:
\begin{equation}\label{2.38}
\begin{aligned}
|\mathcal K_s(t,x)|
&\leq\frac{1}{\Gamma(s/2)}
\int_1^\infty
\lambda^{s/2-1}e^{-\lambda}
(4\pi\lambda)^{-1/2}e^{-t^2/(4\lambda)}
\left(\frac{1}{(2\pi)^2}\int_{\mathbb R^2}e^{-\lambda|k|^4}{\rm d}k\right){\rm d}\lambda\\
&\quad+\frac{1}{\Gamma(s/2)}
\int_0^1\lambda^{s/2-1}e^{-\lambda}
(4\pi\lambda)^{-1/2}e^{-t^2/(4\lambda)}
\lambda^{-1/2}\left|G\left(\frac{x}{\lambda^{1/4}}\right)\right|{\rm d}\lambda\\
&\leq C+C_N\int_0^1
\lambda^{s/2-2}
\left(1+\frac{r}{\lambda^{1/4}}\right)^{-N}{\rm d}\lambda\\
&=C+4C_Nr^{2s-4}
\int_r^\infty\mu^{3-2s}(1+\mu)^{-N}{\rm d}\mu\\
&\leq C\left(1+r^{2s-4}\right),
\end{aligned}
\end{equation}
where $r=d((t,x),(0,0))>0$, $N>4-2s$, and $\mu=r/\lambda^{1/4}$.

Choose $2^{-j_0}\leq\min\{1,r_0\}$ and using \eqref{2.29} and \eqref{2.38}, we have
\begin{equation}\label{2.39}
\begin{aligned}
&\int_0^T\int_{\mathbb R^2}
|\mathcal K_s(t-t',x-x')||u(t',x')|^2{\rm d}x'{\rm d}t'\\
&=\int_{\substack{(t',x')\in(0,T)\times\mathbb R^2\\d(z,z')\geq2^{-j_0}}}
|\mathcal K_s(t-t',x-x')||u(t',x')|^2{\rm d}x'{\rm d}t'\\
&\quad+\sum_{j=j_0}^{\infty}
\int_{\substack{(t',x')\in(0,T)\times\mathbb R^2\\
2^{-j-1}\leq d(z,z')<2^{-j}}}
|\mathcal K_s(t-t',x-x')||u(t',x')|^2{\rm d}x'{\rm d}t'\\
&\leq C\int_0^T\int_{\mathbb R^2}|u(t',x')|^2{\rm d}x'{\rm d}t'
+C\sum_{j=j_0}^{\infty}2^{j(4-2s)}
\int_{\substack{(t',x')\in(0,T)\times\mathbb R^2\\d(z,z')<2^{-j}}}
|u(t',x')|^2{\rm d}x'{\rm d}t'\\
&\leq CT\sup_{0\leq t'\leq T}\|u(t')\|_{L^2(\mathbb R^2)}^2
+C\sum_{j=j_0}^{\infty}2^{j(4-2s)}
(2^{-j})^{2+\frac{\alpha}{4+\alpha}}\\
&\leq C+C\sum_{j=j_0}^{\infty}2^{-j(2s-2+\frac{\alpha}{4+\alpha})}\\
&=C+\frac{C2^{-j_0(2s-2+\frac{\alpha}{4+\alpha})}}
{1-2^{-(2s-2+\frac{\alpha}{4+\alpha})}}
\leq C,
\end{aligned}
\end{equation}
where we use $2s-2+\alpha/(4+\alpha)>0$.

To obtain the weighted estimate by duality, we define the cut-off on $(0,T)\times\mathbb R^2$ and extend it by zero in time:
\[
u_n(t,x)=\min\{|u(t,x)|^2,n\}.
\]
By using Plancherel's identity and \eqref{2.39}, we have
\[
\begin{aligned}
\|g u_n\|_{\mathcal H^{-s}(\mathbb R\times\mathbb R^2)}^2
&=\int_{(0,T)\times\mathbb R^2}
\int_{(0,T)\times\mathbb R^2}\mathcal K_s(z-z')g(z')\overline{g(z)}
u_n(z')u_n(z){\rm d}z'{\rm d}z\\
&\leq\frac12
\int_{(0,T)\times\mathbb R^2}\int_{(0,T)\times\mathbb R^2}
|\mathcal K_s(z-z')|
\bigl(|g(z')|^2+|g(z)|^2\bigr)
u_n(z')u_n(z){\rm d}z'{\rm d}z\\
&=\int_{(0,T)\times\mathbb R^2}
|g(z)|^2u_n(z)
\left(\int_{(0,T)\times\mathbb R^2}
|\mathcal K_s(z-z')|u_n(z'){\rm d}z'\right){\rm d}z\\
&\leq C\int_0^T\int_{\mathbb R^2}|g(t,x)|^2u_n(t,x){\rm d}x{\rm d}t,
\end{aligned}
\]
which further gives
\[
\int_0^T\int_{\mathbb R^2}|g|^2u_n{\rm d}x{\rm d}t
=\langle g,g u_n\rangle
\leq\|g\|_{\mathcal H^s}\|g u_n\|_{\mathcal H^{-s}}\leq C\|g\|_{\mathcal H^s}
\left(\int_0^T\int_{\mathbb R^2}|g|^2u_n{\rm d}x{\rm d}t\right)^{1/2}.
\]
Finally, since $u_n\uparrow |u|^2$ on
$(0,T)\times\mathbb R^2$, using monotone convergence yields
\[
\left(\int_0^T\int_{\mathbb R^2}|u|^2|g|^2{\rm d}x{\rm d}t\right)^{1/2}
\leq C\|g\|_{\mathcal H^s(\mathbb R\times\mathbb R^2)},
\]
which completes the proof of Lemma \ref{lem:2.3}.
\end{proof}

Now we are in the stage to prove the regularity lifting Proposition \ref{prop:2.1}.
\begin{proof}[Proof of Proposition~\ref{prop:2.1}]
We first define the closed subspace of 2--D vector--valued $L^2$ functions with frequencies below $N$ as
\[
V_N
:=\left\{
v\in L^2(\mathbb R^2;\mathbb R^2):
\widehat v(k)=0\ \text{for a.e. }|k|>N
\right\},
\]
and the relevant orthogonal projection as
\[
\widehat{P_Nf}(k)
:=\mathbf1_{\{|k|\leq N\}}\widehat f(k).
\]
Then we denote that
\[
v_N(0)\in V_N,\quad
\int_{\mathbb R^2}\rho_0(x)
\bigl(v_N(0,x)-u_0(x)\bigr)\cdot e(x){\rm d}x=0
\quad\text{for every }e\in V_N.
\]

In order to avoid any loss of regularity, we first consider the following linearized system for given $(\rho,m)$:
\begin{equation}\label{2.40}\left\{\begin{aligned}
&\partial_t(\rho v)
+\operatorname{div}(v\otimes m)
-\nu^1\Delta v
-\nu^2\nabla\operatorname{div}v
+\nabla P(\rho)=0,\\
&v(0)=u_0.
\end{aligned}\right.\end{equation}
Furthermore, by using the Fourier projection $P_N$, for any $e\in V_N$ we have
\begin{equation}\label{2.41}
\left\{
\begin{aligned}
&\begin{aligned}
&\frac{{\rm d}}{{\rm d}t}\int_{\mathbb R^2}\rho v_N\cdot e{\rm d}x
-\int_{\mathbb R^2}(v_N\otimes m):\nabla e{\rm d}x-\int_{\mathbb R^2}P(\rho)\operatorname{div}e{\rm d}x\\
&\qquad\qquad\qquad+\int_{\mathbb R^2}
\bigl(\nu^1\nabla v_N:\nabla e
+\nu^2\operatorname{div}v_N\operatorname{div}e\bigr){\rm d}x
=0,
\end{aligned}\\
&\int_{\mathbb R^2}\rho_0(x)
\bigl(v_N(0,x)-u_0(x)\bigr)\cdot e(x){\rm d}x=0.
\end{aligned}
\right.
\end{equation}

We claim that \eqref{2.41} has a unique $v_N\in H^1(0,T;V_N)$. More precisely, for $e\in V_N$, denote
\[
M(t)e:=P_N(\rho(t)e).
\]
By using $\rho\geq c_1$, the bounded self-adjoint operator $M(t)$ satisfies
\[
\langle M(t)e,e\rangle_{L^2(\mathbb R^2)}
=\int_{\mathbb R^2}\rho(t,x)|e(x)|^2{\rm d}x
\geq c_1\|e\|_{L^2(\mathbb R^2)}^2,
\]
and hence is invertible on $V_N$. On the other hand, by the continuity equation, for every $e,f\in V_N$,
\[
\frac{{\rm d}}{{\rm d}t}\langle M(t)e,f\rangle_{L^2(\mathbb R^2)}
=\int_{\mathbb R^2}m(t,x)\cdot\nabla(e(x)\cdot f(x)){\rm d}x.
\]
Spatial cutoffs justify this identity since $e\cdot f\in L^1$ and
$\|\nabla(e\cdot f)\|_{L^2}\leq C_N\|e\|_{L^2}\|f\|_{L^2}$ by Bernstein's inequality.
Thus $M$ is $C^1$ in operator norm since $m\in C([0,T];L^2(\mathbb R^2))$. For fixed $N$, the remaining bilinear forms in \eqref{2.41} are also bounded by Bernstein's inequality, and $P(\rho)\in L^\infty(0,T;L^2(\mathbb R^2))$. Linear ODE theory on the Hilbert space $V_N$, applied to $M(t)v_N(t)$ with initial value $P_Nm_0$, gives the claimed solution.

Let $e=v_N$ in $\eqref{2.41}_1$ and integration by parts yields that
\begin{equation}\label{2.42}
\begin{aligned}
&\left\langle\partial_t(\rho v_N)(t),v_N(t)\right\rangle
-\int_{\mathbb R^2}\left(v_N(t,x)\otimes m(t,x)\right):\nabla v_N(t,x){\rm d}x\\
&\quad+\nu^1\int_{\mathbb R^2}|\nabla v_N(t,x)|^2{\rm d}x
+\nu^2\int_{\mathbb R^2}|\operatorname{div}v_N(t,x)|^2{\rm d}x\\
&=\int_{\mathbb R^2}P(\rho(t,x))\operatorname{div}v_N(t,x){\rm d}x.
\end{aligned}
\end{equation}
Now we treat the convective term:
\begin{equation}\label{2.43}
\begin{aligned}
&\left\langle\partial_t(\rho v_N),v_N\right\rangle
-\int_{\mathbb R^2}(v_N\otimes m):\nabla v_N{\rm d}x\\
&\quad=\frac12\frac{{\rm d}}{{\rm d}t}\int_{\mathbb R^2}\rho|v_N|^2{\rm d}x
+\frac12\left(
\left\langle\partial_t\rho,|v_N|^2\right\rangle
-\int_{\mathbb R^2}m\cdot\nabla|v_N|^2{\rm d}x
\right)\\
&\quad=\frac12\frac{{\rm d}}{{\rm d}t}\int_{\mathbb R^2}\rho|v_N|^2{\rm d}x,
\end{aligned}
\end{equation}
where the last equality follows from
\[
\left\langle\partial_t\rho,|v_N|^2\right\rangle
=-\left\langle\operatorname{div}m,|v_N|^2\right\rangle
=\int_{\mathbb R^2}m\cdot\nabla|v_N|^2{\rm d}x.
\]
Consequently, plugging \eqref{2.43} into \eqref{2.42}, and applying Cauchy--Schwarz and Young's inequalities, we have
\begin{equation}\label{2.44}
\begin{aligned}
\frac12\frac{{\rm d}}{{\rm d}t}\int_{\mathbb R^2}\rho|v_N|^2{\rm d}x
+{\nu^1}\int_{\mathbb R^2}|\nabla v_N|^2{\rm d}x
&\leq\int_{\mathbb R^2}P(\rho)\operatorname{div}v_N{\rm d}x\\
&\leq\left(\int_{\mathbb R^2}|P(\rho)|^2{\rm d}x\right)^{1/2}
\left(\int_{\mathbb R^2}|\nabla v_N|^2{\rm d}x\right)^{1/2}\\
&\leq\frac{1}{2{\nu^1}}\int_{\mathbb R^2}|P(\rho)|^2{\rm d}x
+\frac{{\nu^1}}{2}\int_{\mathbb R^2}|\nabla v_N|^2{\rm d}x.
\end{aligned}
\end{equation}
Integrating \eqref{2.44} over \(t\in[0,\tau]\), for \(0\leq\tau\leq T\), we obtain the following standard energy estimate
\begin{equation}\label{2.45}
\begin{aligned}
\frac12\int_{\mathbb R^2}\rho(\tau,x)|v_N(\tau,x)|^2{\rm d}x
+\frac{{\nu^1}}{2}\int_0^\tau\int_{\mathbb R^2}
|\nabla v_N(t,x)|^2{\rm d}x{\rm d}t
\leq&
\frac12\int_{\mathbb R^2}\rho_0(x)|v_N(0,x)|^2{\rm d}x\\
&+\frac{1}{2{\nu^1}}\int_0^\tau\int_{\mathbb R^2}
|P(\rho(t,x))|^2{\rm d}x{\rm d}t.
\end{aligned}
\end{equation}
By \eqref{2.45} and $\rho\geq c_1$, along a subsequence such that
\[
v_N\rightharpoonup v\ \text{in }L^2(0,T;H^1(\mathbb{R}^2)),\quad
v_N\overset{*}{\rightharpoonup}v\ \text{in }L^\infty(0,T;L^2(\mathbb R^2)),
\]
where the initial projections are uniformly bounded since
$\int_{\mathbb R^2}\rho_0|v_N(0)|^2{\rm d}x\leq\int_{\mathbb R^2}\rho_0|u_0|^2{\rm d}x$. Since $P_Nu_0\to u_0$ in $L^2$ and $c_1\leq\rho_0\leq c_2$, the best approximation property also gives $v_N(0)\to u_0$ in $L^2$.
Testing \eqref{2.41} by $P_N\varphi$ for each smooth compactly supported test $\varphi$ and passing to the limit yields the weak formulation of \eqref{2.40} with initial momentum $m_0$. In particular, $\nabla P_N\varphi\to\nabla\varphi$ uniformly, so $(m\cdot\nabla)P_N\varphi\to(m\cdot\nabla)\varphi$ in $L^2$.

Now we concern $w:=u-v$. Subtracting the weak formulation of \eqref{2.40} from \eqref{1.3} cancels the pressure and initial momentum. Thus for every $\varphi\in C_c^\infty([0,T)\times\mathbb R^2;\mathbb R^2)$,
\begin{equation}
\int_0^T\int_{\mathbb R^2}
w\cdot
\left[\rho\partial_t\varphi
+(m\cdot\nabla)\varphi
+\nu^1\Delta\varphi
+\nu^2\nabla\operatorname{div}\varphi
\right]{\rm d}x{\rm d}t=0.
\label{2.46}
\end{equation}
Since $w$ does not possess enough regularity, we cannot directly perform energy estimates for it. We therefore turn to considering its dual problem which reads as follows:
\begin{equation}\label{2.47}
\begin{cases}
-\rho\partial_t\varphi
-(m\cdot\nabla)\varphi
-\nu^1\Delta\varphi
-\nu^2\nabla\operatorname{div}\varphi=w
&\text{in }(a,b)\times\mathbb R^2,\\
\varphi(b)=0.
\end{cases}
\end{equation}
Start with $a=0$. On each subsequent interval, use the conclusion already obtained that $w=0$ a.e. on $(0,a)\times\mathbb R^2$.

Let $I=[a,b]$,
$0\leq a<b\leq T$, $b-a\leq1$. For $\varphi_N\in H^1(I;V_N)\cap L^2(I;H^2(\mathbb R^2))$
with $\varphi_N(b)=0$, denote the extension as
\[
\widetilde{\varphi}_N(t,x)=
\begin{cases}
0,&t\le2a-b,\\
\varphi_N(2a-t,x),&2a-b<t<a,\\
\varphi_N(t,x),&a\le t<b,\\
0,&t\ge b.
\end{cases}
\]

Then we have
\begin{equation}\label{2.48}
\begin{aligned}
\|\partial_t\widetilde{\varphi}_N\|_{L^2(\mathbb R\times\mathbb R^2)}^2
&=2\|\partial_t\varphi_N\|_{L^2(I\times\mathbb R^2)}^2,\\
\|\Delta\widetilde{\varphi}_N\|_{L^2(\mathbb R\times\mathbb R^2)}^2
&=2\|\Delta\varphi_N\|_{L^2(I\times\mathbb R^2)}^2,\\
\|\varphi_N\|_{L^2(I\times\mathbb R^2)}^2
&\leq(b-a)^2\|\partial_t\varphi_N\|_{L^2(I\times\mathbb R^2)}^2,\\
\|\nabla\widetilde{\varphi}_N\|_{L^2(\mathbb R\times\mathbb R^2)}^2
&=-2\int_a^b\int_{\mathbb R^2}
\varphi_N\cdot\Delta\varphi_N{\rm d}x{\rm d}t\\
&\leq2(b-a)
\|\partial_t\varphi_N\|_{L^2(I\times\mathbb R^2)}
\|\Delta\varphi_N\|_{L^2(I\times\mathbb R^2)}.
\end{aligned}
\end{equation}

By the same linear ODE argument on $V_N$ as in \eqref{2.41}, the following system has a unique solution $\varphi_N\in H^1(I;V_N)$:
\begin{equation}\label{2.49}
\begin{cases}
-P_N\left(\rho\partial_t\varphi_N
+(m\cdot\nabla)\varphi_N\right)
-\nu^1\Delta\varphi_N
-\nu^2\nabla\operatorname{div}\varphi_N=P_Nw
&\text{in }I\times\mathbb R^2,\\
\varphi_N(b)=0.
\end{cases}
\end{equation}

Testing \eqref{2.49} by $-\partial_t\varphi_N$ and integrating
over $I\times\mathbb R^2$ gives that
\begin{equation}\label{2.50}
\begin{aligned}
&\int_a^b\int_{\mathbb R^2}
\rho|\partial_t\varphi_N|^2{\rm d}x{\rm d}t
+\frac12\left(
\nu^1\|\nabla\varphi_N(a)\|_{L^2(\mathbb R^2)}^2
+\nu^2\|\operatorname{div}\varphi_N(a)\|_{L^2(\mathbb R^2)}^2
\right)\\
&\qquad=-\int_a^b\int_{\mathbb R^2}
\left[w+(m\cdot\nabla)\varphi_N\right]
\cdot\partial_t\varphi_N{\rm d}x{\rm d}t\\
&\qquad\leq\left(
\|w\|_{L^2(I\times\mathbb R^2)}
+\|(m\cdot\nabla)\varphi_N\|_{L^2(I\times\mathbb R^2)}
\right)
\|\partial_t\varphi_N\|_{L^2(I\times\mathbb R^2)},
\end{aligned}
\end{equation}
which combining with $\rho\geq c_1$ and Young's inequality gives that
\[
\frac{c_1}{2}\|\partial_t\varphi_N\|_{L^2}^2
+\frac{\nu^1}{2}\|\nabla\varphi_N(a)\|_{L^2(\mathbb R^2)}^2
\leq C\left(
\|w\|_{L^2}^2+
\|(m\cdot\nabla)\varphi_N\|_{L^2}^2
\right).
\]
Fix $1-\alpha/[2(4+\alpha)]<s<1$. We still need to estimate $\|(m\cdot\nabla)\varphi_N\|_{L^2(I\times\mathbb R^2)}$. Since $|k|^2(1+\tau^2+|k|^4)^{1/2}\leq C(|k|^2+\tau^2+|k|^4)$, the low-frequency term is controlled by the last inequality in \eqref{2.48}. Using $\rho\leq c_2$, Lemma \ref{lem:2.3} by density, \eqref{2.48}, Plancherel's identity and interpolation, we obtain
\begin{equation}\label{2.51}
\begin{aligned}
\|(m\cdot\nabla)\varphi_N\|_{L^2(I\times\mathbb R^2)}
&\leq c_2
\left(\int_0^T\int_{\mathbb R^2}
|u(t,x)|^2|\nabla\widetilde{\varphi}_N(t,x)|^2{\rm d}x{\rm d}t
\right)^{1/2}\\
&\leq C\|\nabla\widetilde{\varphi}_N\|_{\mathcal H^s(\mathbb R\times\mathbb R^2)}\\
&\leq C
\|\nabla\widetilde{\varphi}_N\|_{L^2(\mathbb R\times\mathbb R^2)}^{1-s}
\|\nabla\widetilde{\varphi}_N\|_{\mathcal H^1(\mathbb R\times\mathbb R^2)}^s\\
&\leq C
\left(2(b-a)
\|\partial_t\varphi_N\|_{L^2(I\times\mathbb R^2)}
\|\Delta\varphi_N\|_{L^2(I\times\mathbb R^2)}
\right)^{\frac{1-s}{2}}\\
&\qquad\times\left(
C\int_{\mathbb R^2}
\int_{\mathbb R}(|k|^2+\tau^2+|k|^4)
\left|\widehat{\widetilde{\varphi}_N}(\tau,k)\right|^2{\rm d}\tau{\rm d}k
\right)^{\frac{s}{2}}\\
&\leq C(b-a)^{\frac{1-s}{2}}
\|\partial_t\varphi_N\|_{L^2(I\times\mathbb R^2)}^{\frac{1-s}{2}}
\|\Delta\varphi_N\|_{L^2(I\times\mathbb R^2)}^{\frac{1-s}{2}}\\
&\qquad\times\left(
\|\partial_t\varphi_N\|_{L^2(I\times\mathbb R^2)}^2
+\|\Delta\varphi_N\|_{L^2(I\times\mathbb R^2)}^2
\right)^{\frac{s}{2}}\\
&\leq C(b-a)^{\frac{1-s}{2}}
\left(\|\partial_t\varphi_N\|_{L^2(I\times\mathbb R^2)}
+\|\Delta\varphi_N\|_{L^2(I\times\mathbb R^2)}
\right).
\end{aligned}
\end{equation}
It remains to estimate $\|\partial_t\varphi_N\|_{L^2(I\times\mathbb R^2)}$ and $\|\Delta\varphi_N\|_{L^2(I\times\mathbb R^2)}$. By
$\rho\geq c_1$, \eqref{2.50}, the elliptic estimate for \eqref{2.49}, and Parseval's identity, we have
\begin{equation}\label{2.52}
\begin{aligned}
c_1\|\partial_t\varphi_N\|_{L^2(I\times\mathbb R^2)}
&\leq\|w\|_{L^2(I\times\mathbb R^2)}
+\|(m\cdot\nabla)\varphi_N\|_{L^2(I\times\mathbb R^2)},\\
{\nu^1}\|\Delta\varphi_N\|_{L^2(I\times\mathbb R^2)}
&\leq\|\nu^1\Delta\varphi_N
+\nu^2\nabla\operatorname{div}\varphi_N\|_{L^2(I\times\mathbb R^2)}\\
&=\|P_N(w+\rho\partial_t\varphi_N
+(m\cdot\nabla)\varphi_N)\|_{L^2(I\times\mathbb R^2)}\\
&\leq\|w\|_{L^2(I\times\mathbb R^2)}
+c_2\|\partial_t\varphi_N\|_{L^2(I\times\mathbb R^2)}
+\|(m\cdot\nabla)\varphi_N\|_{L^2(I\times\mathbb R^2)}.
\end{aligned}
\end{equation}
Using \eqref{2.51} and \eqref{2.52}, and choosing
$b-a$ sufficiently small, we absorb the terms containing
$(b-a)^{(1-s)/2}$ and obtain
\begin{equation}\label{2.53}
\begin{aligned}
\|\partial_t\varphi_N\|_{L^2(I\times\mathbb R^2)}
+\|\Delta\varphi_N\|_{L^2(I\times\mathbb R^2)}
+\|(m\cdot\nabla)\varphi_N\|_{L^2(I\times\mathbb R^2)}\leq C\|w\|_{L^2(I\times\mathbb R^2)},
\end{aligned}
\end{equation}
which leads the uniform bounds independent of $N$:
\[
\varphi_N\in
H^1(I;L^2(\mathbb R^2))
\cap L^2(I;H^2(\mathbb R^2)).
\]

For fixed $N$, time mollification and translation of $\widetilde{\varphi}_N$ give smooth approximations vanishing near $b$ and converging in $H^1(\mathbb R;V_N)$. Their spatial derivatives through order two converge uniformly by Bernstein's inequality. We may remove the spatial cutoffs in \eqref{2.46} by $L^2$ convergence in the linear terms and $|w||m|\in L^1$ in the transport term. Since $w=0$ before $a$, this gives \eqref{2.46} on $I$ with $\varphi=\varphi_N$. By \eqref{2.49}, the expression in parentheses below is orthogonal to $V_N$.
Using this orthogonality in \eqref{2.46}, then applying
\eqref{2.53} and Parseval's inequality, it gives that
\begin{equation}\label{2.54}
\begin{aligned}
\|w\|_{L^2(I\times\mathbb R^2)}^2
&=\int_a^b\int_{\mathbb R^2}
w\cdot\left(
w+\rho\partial_t\varphi_N
+(m\cdot\nabla)\varphi_N
+\nu^1\Delta\varphi_N
+\nu^2\nabla\operatorname{div}\varphi_N
\right){\rm d}x{\rm d}t\\
&=\int_a^b\int_{\mathbb R^2}
(w-P_Nw)\cdot\left(
w+\rho\partial_t\varphi_N
+(m\cdot\nabla)\varphi_N
+\nu^1\Delta\varphi_N
+\nu^2\nabla\operatorname{div}\varphi_N
\right){\rm d}x{\rm d}t\\
&\leq C\|w-P_Nw\|_{L^2(I\times\mathbb R^2)}
\|w\|_{L^2(I\times\mathbb R^2)}
\longrightarrow0
\qquad\text{as }N\to\infty,
\end{aligned}
\end{equation}
which means that
$w=0$ a.e. on $I\times\mathbb R^2$. Iterating over a finite partition of $[0,T]$ into intervals of this length or shorter gives $w=0$ a.e. on $[0,T]\times\mathbb R^2$.

Finally, we have
\[
u=\rho^{-1}m\in C([0,T];L^2(\mathbb R^2))
\cap L^2(0,T;H^1(\mathbb R^2)),
\]
which completes the proof of Proposition \ref{prop:2.1}.
\end{proof}

\section{Proof of uniqueness}\label{sec:3}
Since we only have $\nabla u\in L^2_x$, we are still unable to derive $\nabla u\in L^{\infty}_x$. This may cause the Lagrangian coordinate map may not be bi-Lipschitz, and hence it may be impossible to pull back to the Eulerian coordinates. To overcome this difficulty, we prove the following Lemma \ref{lem:weighted-lipschitz}, which shows that $\nabla u$ has higher regularity.
\begin{lemma}
\label{lem:weighted-lipschitz}
Let $(\rho,m)$ be a finite-energy weak solution to 2--D CNS \eqref{1.1} defined as Definition~\ref{def:1.1} and $u=\rho^{-1}m$. Then it holds that
\begin{equation}\label{3.1}
\nabla u\in L^1(0,T;L^\infty(\mathbb R^2)),
\quad\sqrt{t}\nabla u\in L^2(0,T;L^\infty(\mathbb R^2)).
\end{equation}
\end{lemma}

\begin{proof}
We use Campanato-type estimates to compensate for the lack of regularity. To begin with, fix $1-\alpha/[2(4+\alpha)]<s<1$. Let $0<S\leq T/2$ and choose $0<R_0\leq1$ sufficiently small that Lemma \ref{lem:2.2} applies for every $0<r\leq R_0$. Set
\[
R=\min\{R_0,\sqrt S/2\},\quad r_j=2^{-j}R,\quad j\geq0.
\]
For $t\in(S,2S)$ and $x\in\mathbb R^2$, we denote the parabolic cylinder as
\[
Q_{r_j}(t,x)=(t-r_j^2,t)\times B_{r_j}(x).
\]
Note the fact that
\[
0<\frac{3S}{4}\leq S-R^2<t-r_j^2<t<T,
\]
by using Lemma \ref{lem:2.2} on $Q_{r_j}(t,x)$, we have
\begin{equation}\label{3.2}
\begin{aligned}
\|u\|_{L^2(Q_{r_j}(t,x))}
&=\left(\int_{t-r_j^2}^{t}\int_{B_{r_j}(x)}
|u(\tau,y)|^2{\rm d}y{\rm d}\tau\right)^{1/2}\\
&\leq\left(Cr_j^{2+\frac{\alpha}{4+\alpha}}\right)^{1/2}
\leq C r_j^{1+\frac{\alpha}{2(4+\alpha)}}.
\end{aligned}
\end{equation}
In particular, taking $j=0$ we have
\begin{equation}\label{3.3}
R^{-3}\|u\|_{L^2(Q_R(t,x))}
\leq C R^{-2+\frac{\alpha}{2(4+\alpha)}}.
\end{equation}

In order to obtain Campanato-type estimates, we need to make use of $\eqref{1.1}$. Specifically, we have
\[
\begin{aligned}
&\partial_\tau\left(\rho\Bar{u}_{\ell}\right)
+\operatorname{div}_y\left(
\Bar{u}_{\ell}\otimes m\right)-\nu^1\Delta_y u-\nu^2\nabla_y\operatorname{div}_y u
+\nabla_y P(\rho)=0,\quad(\tau,y)\in Q_{r_{\ell}}(t,x),
\end{aligned}
\]
which combining with the fact that
\[
\begin{aligned}
\partial_\tau\Bar{u}_{\ell}
=\frac{1}{\rho(t,x)}
\partial_\tau\left(\rho(\tau,y)
\Bar{u}_{\ell}\right)+\partial_\tau\left(
\left(1-\frac{\rho(\tau,y)}{\rho(t,x)}\right)
\Bar{u}_{\ell}\right),\quad(\tau,y)\in Q_{r_{\ell}}(t,x),
\end{aligned}
\]
further gives for $(\tau,y)\in Q_{r_{\ell}}(t,x)$,
\begin{equation}\label{3.4}
\begin{aligned}
&\left[\partial_\tau-\frac{1}{\rho(t,x)}
\bigl(\nu^1\Delta_y+\nu^2\nabla_y\operatorname{div}_y\bigr)\right]
\Bar{u}_{\ell}\\
&\quad=\partial_\tau\left[
\left(1-\frac{\rho(\tau,y)}{\rho(t,x)}\right)
\Bar{u}_{\ell}\right]-\frac{1}{\rho(t,x)}\operatorname{div}_y\left[
\Bar{u}_{\ell}\otimes m(\tau,y)
+\bigl(P(\rho(\tau,y))-P(\rho(t,x))\bigr)I_2\right],
\end{aligned}
\end{equation}
where
\[
\Bar{u}_{\ell}:=u-\frac{1}{|Q_{r_\ell}(t,x)|}
\int_{Q_{r_\ell}(t,x)}u(\tau,y){\rm d}y{\rm d}\tau.
\]

The average subtracted in $\bar u_i$ is constant in $(\tau,y)$, so the same calculation gives \eqref{3.4} on the whole strip $(t-r_i^2,t)\times\mathbb R^2$. To transfer the time derivative on its right-hand side to the test function, for $f\in L^2((t-r_i^2,t)\times\mathbb R^2;\mathbb R^2)$ let $
\varphi_f\in
H^1\left((t-r_i^2,t);L^2(\mathbb R^2;\mathbb R^2)\right)
\cap
L^2\left((t-r_i^2,t);H^2(\mathbb R^2;\mathbb R^2)\right)$ solve
\begin{equation}\label{3.5}
\begin{cases}
-\partial_\tau\varphi_f-\rho(t,x)^{-1}
\left(\nu^1\Delta_y\varphi_f+
\nu^2\nabla_y\operatorname{div}_y\varphi_f\right)=f,
&t-r_i^2<\tau<t,\quad y\in\mathbb R^2,\\
\varphi_f(t,y)=0,
&y\in\mathbb R^2.
\end{cases}
\end{equation}
The constant-coefficient backward equation has a unique solution in this class by the spatial Fourier transform. For $\|f\|_{L^2((t-r_i^2,t)\times\mathbb R^2)}\leq1$, testing by $-\partial_\tau\varphi_f$ and using the elliptic estimate as in \eqref{2.52} gives the first bound below. The last inequality of \eqref{2.48} on an interval of length $r_i^2$ gives the second bound, and Lemma \ref{lem:2.3} and \eqref{2.51} give the third:
\begin{equation}\label{3.6}
\begin{aligned}
&\|\partial_\tau\varphi_f\|_{L^2((t-r_i^2,t)\times\mathbb R^2)}
+\|\Delta_y\varphi_f\|_{L^2((t-r_i^2,t)\times\mathbb R^2)}
\leq C,\\
&\|\nabla_y\varphi_f\|_{L^2((t-r_i^2,t)\times\mathbb R^2)}
\leq C r_i,\\
&\|(m\cdot\nabla_y)\varphi_f\|_{L^2((t-r_i^2,t)\times\mathbb R^2)}
\leq C r_i^{1-s}.
\end{aligned}
\end{equation}

For $f\in L^2(Q_{r_i}(t,x);\mathbb R^2)$ we extend $f$ by zero to the strip. First take $f\in C_c^\infty(Q_{r_i}(t,x);\mathbb R^2)$. The spatial Fourier formula for \eqref{3.5} gives rapid spatial decay of $\varphi_f$ and its derivatives, so spatial cutoffs can be removed. Testing \eqref{3.4} on the strip, using $\varphi_f(t)=0$ and splitting the spatial integrals at $B_{r_i}(x)$, gives the following identity. For general $f\in L^2(Q_{r_i}(t,x);\mathbb R^2)$ the sum of the exterior and initial terms is understood by density, since the left-hand side and the two local pairings are continuous in $f$ by \eqref{3.6}.
\begin{equation}\label{3.7}
\begin{aligned}
&\int_{t-r_i^2}^{t}\int_{B_{r_i}(x)}
\bar u_i(\tau,y)\cdot f(\tau,y){\rm d}y{\rm d}\tau\\
&=\left\langle
\partial_\tau\left[
\mathbf1_{Q_{r_i}(t,x)}
\left(1-\frac{\rho(\tau,y)}{\rho(t,x)}\right)\bar u_i
\right],\varphi_f
\right\rangle\\
&\quad+\left\langle
-\frac1{\rho(t,x)}
\operatorname{div}_y\left[
\mathbf1_{Q_{r_i}(t,x)}
\left(\bar u_i\otimes m+
\bigl(P(\rho(\tau,y))-P(\rho(t,x))\bigr)I_2\right)
\right],\varphi_f
\right\rangle\\
&\quad-\int_{t-r_i^2}^{t}\int_{\mathbb R^2\setminus B_{r_i}(x)}
\left(1-\frac{\rho(\tau,y)}{\rho(t,x)}\right)
\bar u_i(\tau,y)\cdot\partial_\tau\varphi_f(\tau,y){\rm d}y{\rm d}\tau\\
&\quad+\frac1{\rho(t,x)}
\int_{t-r_i^2}^{t}\int_{\mathbb R^2\setminus B_{r_i}(x)}
\left[\bar u_i(\tau,y)\cdot
\bigl(m(\tau,y)\cdot\nabla_y\bigr)\varphi_f(\tau,y)
\right.\\
&\qquad\qquad\qquad\left.
+\bigl(P(\rho(\tau,y))-P(\rho(t,x))\bigr)
\operatorname{div}_y\varphi_f(\tau,y)
\right]{\rm d}y{\rm d}\tau\\
&\quad+\int_{\mathbb R^2}
\frac{\rho(t-r_i^2,y)}{\rho(t,x)}
\bar u_i(t-r_i^2,y)\cdot
\varphi_f(t-r_i^2,y){\rm d}y.
\end{aligned}
\end{equation}
Using the definition of the dual norm, we obtain
\begin{equation}\label{3.8}
\begin{aligned}
&r_i^{-3}\|\bar u_i\|_{L^2(Q_{r_i}(t,x))}\\
&\leq r_i^{-3}
\sup_{\substack{f\in L^2(Q_{r_i}(t,x);\mathbb R^2)\\
\|f\|_{L^2(Q_{r_i}(t,x))}\leq1}}
\Bigg|-\int_{t-r_i^2}^{t}\int_{B_{r_i}(x)}
\left(1-\frac{\rho(\tau,y)}{\rho(t,x)}\right)
\bar u_i\cdot\partial_\tau\varphi_f{\rm d}y{\rm d}\tau\\
&\qquad\qquad+\frac{1}{\rho(t,x)}
\int_{t-r_i^2}^{t}\int_{B_{r_i}(x)}
\bar u_i\cdot(m\cdot\nabla_y)\varphi_f{\rm d}y{\rm d}\tau\\
&\qquad\qquad+\frac{1}{\rho(t,x)}
\int_{t-r_i^2}^{t}\int_{B_{r_i}(x)}
\bigl(P(\rho(\tau,y))-P(\rho(t,x))\bigr)
\operatorname{div}_y\varphi_f{\rm d}y{\rm d}\tau\Bigg|\\
&\quad+r_i^{-3}\sup_{\substack{f\in L^2(Q_{r_i}(t,x);\mathbb R^2)\\
\|f\|_{L^2(Q_{r_i}(t,x))}\leq1}}
\Bigg|-\int_{t-r_i^2}^{t}\int_{\mathbb R^2\setminus B_{r_i}(x)}
\left(1-\frac{\rho(\tau,y)}{\rho(t,x)}\right)
\bar u_i(\tau,y)\cdot\partial_\tau\varphi_f(\tau,y){\rm d}y{\rm d}\tau\\
&\qquad\qquad\qquad\qquad\qquad+\frac1{\rho(t,x)}
\int_{t-r_i^2}^{t}\int_{\mathbb R^2\setminus B_{r_i}(x)}
\bar u_i(\tau,y)\cdot
\bigl(m(\tau,y)\cdot\nabla_y\bigr)\varphi_f(\tau,y){\rm d}y{\rm d}\tau\\
&\qquad\qquad\qquad\qquad\qquad+\frac1{\rho(t,x)}\int_{t-r_i^2}^{t}\int_{\mathbb R^2\setminus B_{r_i}(x)}\bigl(P(\rho(\tau,y))-P(\rho(t,x))\bigr)
\operatorname{div}_y\varphi_f(\tau,y)
{\rm d}y{\rm d}\tau\\
&\qquad\qquad\qquad\qquad\qquad+\int_{\mathbb R^2}
\frac{\rho(t-r_i^2,y)}{\rho(t,x)}
\bar u_i(t-r_i^2,y)\cdot
\varphi_f(t-r_i^2,y){\rm d}y\Bigg|\\
&=:J_1+J_2
\end{aligned}
\end{equation}

We begin by handling the local term $J_1$, by using \eqref{2.7}, \eqref{2.8}, \eqref{3.6} and the Cauchy--Schwarz inequality, we have
\begin{align}
J_1
&\leq C r_i^{-3}
\sup_{\substack{f\in L^2(Q_{r_i}(t,x);\mathbb R^2)\\
\|f\|_{L^2(Q_{r_i}(t,x))}\leq1}}
\Bigg[r_i^{\frac{2\alpha}{2+\alpha}}
\|\bar u_i\|_{L^2(Q_{r_i}(t,x))}
\|\partial_\tau\varphi_f\|_{L^2((t-r_i^2,t)\times\mathbb R^2)}\notag\\
&\qquad\qquad+\frac{1}{c_1}
\|\bar u_i\|_{L^2(Q_{r_i}(t,x))}
\|(m\cdot\nabla_y)\varphi_f\|_{L^2((t-r_i^2,t)\times\mathbb R^2)}\notag\\
&\qquad\qquad+C r_i^{\frac{2\alpha}{2+\alpha}}
|Q_{r_i}(t,x)|^{1/2}
\|\nabla_y\varphi_f\|_{L^2((t-r_i^2,t)\times\mathbb R^2)}
\Bigg]\label{3.9}\\
&\leq C r_i^{-3}
\left[r_i^{\frac{2\alpha}{2+\alpha}}\|\bar u_i\|_{L^2(Q_{r_i}(t,x))}
+r_i^{1-s}\|\bar u_i\|_{L^2(Q_{r_i}(t,x))}
+r_i^{\frac{2\alpha}{2+\alpha}}r_i^2r_i
\right]\notag\\
&=C\left(r_i^{\frac{2\alpha}{2+\alpha}}+r_i^{1-s}\right)
r_i^{-3}\|\bar u_i\|_{L^2(Q_{r_i}(t,x))}
+C r_i^{\frac{2\alpha}{2+\alpha}},\notag
\end{align}
where we also use the fact that $|Q_{r_i}(t,x)|^{\frac{1}{2}}\leq Cr_i^2$.

For $J_2$, define $v_i$ on the whole strip by
\[
\begin{aligned}
&\int_{t-r_i^2}^{t}\int_{\mathbb R^2}v_i\cdot f{\rm d}y{\rm d}\tau\\
&=-\int_{Q_{r_i}(t,x)}
\left(1-\frac{\rho(\tau,y)}{\rho(t,x)}\right)
\bar u_i\cdot\partial_\tau\varphi_f{\rm d}y{\rm d}\tau\\
&\quad+\frac{1}{\rho(t,x)}\int_{Q_{r_i}(t,x)}
\left[\bar u_i\cdot(m\cdot\nabla_y)\varphi_f
+\bigl(P(\rho(\tau,y))-P(\rho(t,x))\bigr)
\operatorname{div}_y\varphi_f\right]{\rm d}y{\rm d}\tau.
\end{aligned}
\]
For arbitrary $f\in L^2((t-r_i^2,t)\times\mathbb R^2;\mathbb R^2)$, the calculation in \eqref{3.9} and homogeneity of \eqref{3.6} bound the absolute value of the right-hand side by
\[
C\left[\left(r_i^{\frac{2\alpha}{2+\alpha}}+r_i^{1-s}\right)
\|\bar u_i\|_{L^2(Q_{r_i}(t,x))}+r_i^{3+\frac{2\alpha}{2+\alpha}}\right]
\|f\|_{L^2((t-r_i^2,t)\times\mathbb R^2)}.
\]
The Riesz representation theorem therefore gives a unique $v_i\in L^2((t-r_i^2,t)\times\mathbb R^2)$. Extend $v_i$ by zero for $\tau<t-r_i^2$. In the defining identity take $f$ to be the left-hand side of \eqref{3.5} applied to the restriction of any $\varphi\in C_c^\infty((-\infty,t)\times\mathbb R^2;\mathbb R^2)$. Uniqueness gives $\varphi_f=\varphi$ on the strip, which proves the following system in distributions on $(-\infty,t)\times\mathbb R^2$:
\begin{equation}\label{3.10}
\left\{
\begin{aligned}
&\partial_\tau v_i
-\frac{1}{\rho(t,x)}
\left(\nu^1\Delta_yv_i+\nu^2\nabla_y\operatorname{div}_yv_i\right)\\
&\quad=\partial_\tau\left[
\mathbf1_{Q_{r_i}(t,x)}
\left(1-\frac{\rho(\tau,y)}{\rho(t,x)}\right)\bar u_i
\right]\\
&\qquad-\frac{1}{\rho(t,x)}
\operatorname{div}_y\left[
\mathbf1_{Q_{r_i}(t,x)}
\left(\bar u_i\otimes m+
\bigl(P(\rho(\tau,y))-P(\rho(t,x))\bigr)I_2
\right)
\right],\\
&v_i=0\quad\text{for }\tau<t-r_i^2.
\end{aligned}
\right.
\end{equation}
For $f$ supported in $Q_{r_i}(t,x)$, subtracting the defining identity for $v_i$ from \eqref{3.7}, we have
\begin{equation}\label{3.11}
\begin{aligned}
&-\int_{t-r_i^2}^{t}\int_{\mathbb R^2\setminus B_{r_i}(x)}
\left(1-\frac{\rho(\tau,y)}{\rho(t,x)}\right)
\bar u_i\cdot\partial_\tau\varphi_f{\rm d}y{\rm d}\tau\\
&\quad+\frac{1}{\rho(t,x)}
\int_{t-r_i^2}^{t}\int_{\mathbb R^2\setminus B_{r_i}(x)}
\left[\bar u_i\cdot(m\cdot\nabla_y)\varphi_f
+\bigl(P(\rho(\tau,y))-P(\rho(t,x))\bigr)
\operatorname{div}_y\varphi_f
\right]{\rm d}y{\rm d}\tau\\
&\quad+\int_{\mathbb R^2}
\frac{\rho(t-r_i^2,y)}{\rho(t,x)}
\bar u_i(t-r_i^2,y)\cdot\varphi_f(t-r_i^2,y){\rm d}y\\
&=\int_{Q_{r_i}(t,x)}(\bar u_i-v_i)\cdot f{\rm d}y{\rm d}\tau,
\end{aligned}
\end{equation}
The right-hand sides of \eqref{3.4} and \eqref{3.10} agree in $Q_{r_i}(t,x)$. Thus $\bar u_i-v_i$ solves the homogeneous frozen equation there. Since all scales use the same $\rho(t,x)$, the difference $(\bar u_k-v_k)-(\bar u_{k-1}-v_{k-1})$ also solves that equation in $Q_{r_k}(t,x)$ for $k\geq1$.

For $k\geq1$, the constant-coefficient interior derivative estimate, after parabolic rescaling and subtraction of a constant, gives
\[
\begin{aligned}
&\|\nabla_y(\bar u_k-v_k-\bar u_{k-1}+v_{k-1})\|_{L^\infty(Q_{r_k/2}(t,x))}
+r_k\|\partial_\tau(\bar u_k-v_k-\bar u_{k-1}+v_{k-1})\|_{L^\infty(Q_{r_k/2}(t,x))}\\
&\quad\leq Cr_k^{-3}
\left\|\bar u_k-v_k-\bar u_{k-1}+v_{k-1}
-\frac1{|Q_{r_k}(t,x)|}\int_{Q_{r_k}(t,x)}
(\bar u_k-v_k-\bar u_{k-1}+v_{k-1}){\rm d}y{\rm d}\tau\right\|_{L^2(Q_{r_k}(t,x))}.
\end{aligned}
\]
The same estimate holds for $\bar u_0-v_0$ on $Q_R(t,x)$, with a common $C$ since $c_1\leq\rho(t,x)\leq c_2$. For $i>k$ we have $Q_{r_i}(t,x)\subset Q_{r_k/2}(t,x)$. Its spatial diameter is $2r_i$, its time length is $r_i^2$, and $|Q_{r_i}(t,x)|^{1/2}\leq Cr_i^2$. Hence the centered $L^2$ norm on this cylinder divided by $r_i^3$ is bounded by $C$ times the left-hand side above. For $i=k$ the centered norm is already on the desired cylinder.

Use this estimate once on each term of
\[
\bar u_i-v_i=(\bar u_0-v_0)+
\sum_{k=1}^i\bigl((\bar u_k-v_k)-(\bar u_{k-1}-v_{k-1})\bigr)
\]
after subtracting the average on $Q_{r_i}(t,x)$. The average of $\bar u_i-v_i$ equals the negative average of $v_i$ there. On $Q_{r_k}(t,x)$ centering removes the constant $\bar u_k-\bar u_{k-1}$. Using \eqref{3.11} and $r_{k-1}=2r_k$, we obtain
\begin{align}
J_2
&=r_i^{-3}
\sup_{\substack{f\in L^2(Q_{r_i}(t,x);\mathbb R^2)\\
\|f\|_{L^2(Q_{r_i}(t,x))}\leq1}}
\left|\int_{Q_{r_i}(t,x)}(\bar u_i-v_i)\cdot f{\rm d}y{\rm d}\tau
\right|\notag\\
&=r_i^{-3}\|\bar u_i-v_i\|_{L^2(Q_{r_i}(t,x))}\notag\\
&\leq r_i^{-3}\left\|(\bar u_i-v_i)-\frac{1}{|Q_{r_i}(t,x)|}\int_{Q_{r_i}(t,x)}(\bar u_i-v_i){\rm d}y{\rm d}\tau\right\|_{L^2(Q_{r_i}(t,x))}\notag\\
&\quad+r^{-3}_i\|v_i\|_{L^2(Q_{r_i}(t,x))}\notag\\
&\leq CR^{-3}\left\|(\bar u_0-v_0)-\frac{1}{|Q_{R}(t,x)|}\int_{Q_{R}(t,x)}(\bar u_0-v_0){\rm d}y{\rm d}\tau\right\|_{L^2(Q_{R}(t,x))}\notag\\
&\quad+C\sum_{k=1}^ir^{-3}_k\Bigg\|((\bar u_k-v_k)-(\bar u_{k-1}-v_{k-1}))\notag\\
&\qquad\quad-\frac{1}{|Q_{r_k}(t,x)|}\int_{Q_{r_k}(t,x)}\bigl((\bar u_k-v_k)-(\bar u_{k-1}-v_{k-1})\bigr){\rm d}y{\rm d}\tau\Bigg\|_{L^2(Q_{r_k}(t,x))}\label{3.12}\\
&\quad+r^{-3}_i\|v_i\|_{L^2(Q_{r_i}(t,x))}\notag\\
&\leq C R^{-3}\|u\|_{L^2(Q_R(t,x))}+C R^{-3}\|v_0\|_{L^2(Q_R(t,x))}\notag\\
&\quad+C\sum_{k=1}^ir^{-3}_k\left(\|v_k\|_{L^2(Q_{r_k}(t,x))}+\|v_{k-1}\|_{L^2(Q_{r_{k-1}}(t,x))}\right)\notag\\
&\leq C R^{-3}\|u\|_{L^2(Q_R(t,x))}+C\sum_{k=0}^ir^{-3}_k\|v_k\|_{L^2(Q_{r_k}(t,x))}\notag\\
&\leq C R^{-3}\|u\|_{L^2(Q_R(t,x))}+C\sum_{k=0}^ir^{-3}_k
\sup_{\substack{f\in L^2(Q_{r_k}(t,x);\mathbb R^2)\\\|f\|_{L^2(Q_{r_k}(t,x))}\leq1}}
\Bigg(r_k^{\frac{2\alpha}{2+\alpha}}
\|\bar u_k\|_{L^2(Q_{r_k}(t,x))}
\|\partial_\tau\varphi_f\|_{L^2}\notag\\
&\qquad+\|\bar u_k\|_{L^2(Q_{r_k}(t,x))}
\|(m\cdot\nabla_y)\varphi_f\|_{L^2}+r_k^{\frac{2\alpha}{2+\alpha}}|Q_{r_k}(t,x)|^{1/2}\|\nabla_y\varphi_f\|_{L^2}\Bigg)\notag\\
&\leq C R^{-3}\|u\|_{L^2(Q_R(t,x))}
+C\sum_{k=0}^{i}
\left(r_k^{\frac{2\alpha}{2+\alpha}}+r_k^{1-s}\right)
r_k^{-3}\|\bar u_k\|_{L^2(Q_{r_k}(t,x))}
+C\sum_{k=0}^{i}r_k^{\frac{2\alpha}{2+\alpha}},\notag
\end{align}
where in the $k$th summand $\varphi_f$ solves \eqref{3.5} on $(t-r_k^2,t)\times\mathbb R^2$ for the zero extension of $f$, and we use \eqref{3.6} at that scale.

Plugging \eqref{3.9} and \eqref{3.12} into \eqref{3.8}, we have
\begin{equation}\label{3.13}
\begin{aligned}
\max_{0\leq i\leq j}r_i^{-3}
\left\|\bar u_i\right\|_{L^2(Q_{r_i}(t,x))}
&\leq CR^{-3}\|u\|_{L^2(Q_R(t,x))}
+C\sum_{i=0}^{j}r_i^{1-s}\\
&\quad+C\left(\sum_{i=0}^{j}r_i^{1-s}\right)
\max_{0\leq\ell\leq j}r_\ell^{-3}
\left\|\bar u_{\ell}
\right\|_{L^2(Q_{r_\ell}(t,x))},
\end{aligned}
\end{equation}
where we also use the fact that $0<1-s<2\alpha/(2+\alpha)$ and $r_i\leq R_0\leq 1$.

Next, we further need to choose $R_0$ sufficiently small to absorb the last term in \eqref{3.13} so as to close the estimate:
\[
C\sum_{i=0}^{j}r_i^{1-s}
\leq CR^{1-s}\sum_{i=0}^{\infty}2^{-i(1-s)}
=\frac{CR^{1-s}}{1-2^{-(1-s)}}
\leq\frac{CR_0^{1-s}}{1-2^{-(1-s)}}\leq\frac12,
\]
which combining with \eqref{3.3} and \eqref{3.13}, we obtain the Campanato-type estimates
\begin{equation}\label{3.14}
\begin{aligned}
\left\|\bar u_j
\right\|_{L^2(Q_{r_j}(t,x))}\leq Cr^3_j\left(1+R^{-3}\|u\|_{L^2(Q_R(t,x))}\right)
\leq Cr^3_jR^{-2+\alpha/[2(4+\alpha)]},\quad j\geq0.
\end{aligned}
\end{equation}

To recover $\nabla u$, take $(t,x)$ and $(t,x')$ to be Lebesgue points for the backward parabolic cylinders at the same time $t$. We begin with
\begin{equation}\label{3.15}
\begin{aligned}
|u(t,x)-u(t,x')|
&\leq\left|\frac1{|Q_{r_j}(t,x)|}\int_{Q_{r_j}(t,x)}u(\tau,y){\rm d}y{\rm d}\tau
-\frac1{|Q_{r_j}(t,x')|}\int_{Q_{r_j}(t,x')}u(\tau,y){\rm d}y{\rm d}\tau\right|\\
&\quad+\left|u(t,x)-\frac1{|Q_{r_j}(t,x)|}\int_{Q_{r_j}(t,x)}u(\tau,y){\rm d}y{\rm d}\tau\right|\\
&\quad+\left|u(t,x')-\frac1{|Q_{r_j}(t,x')|}\int_{Q_{r_j}(t,x')}u(\tau,y){\rm d}y{\rm d}\tau\right|\\
&=:K_1+K_2+K_3.
\end{aligned}
\end{equation}
where $0<\operatorname{dist}_{\mathbb R^2}(x,x')\leq R$ and $r_{j+1}<\operatorname{dist}_{\mathbb R^2}(x,x')\leq r_j$.

In order to control $K_2$ and $K_3$, we derive from \eqref{3.14} that
\begin{align}
&\left|
\frac{1}{|Q_{r_{N}}(t,x)|}
\int_{Q_{r_{N}}(t,x)}u(\tau,y){\rm d}y{\rm d}\tau
-\frac{1}{|Q_{r_j}(t,x)|}
\int_{Q_{r_j}(t,x)}u(\tau,y){\rm d}y{\rm d}\tau
\right|\notag\\
&=\left|\sum_{k=j}^{N-1}\left(\frac{1}{|Q_{r_{k+1}}(t,x)|}
\int_{Q_{r_{k+1}}(t,x)}u(\tau,y){\rm d}y{\rm d}\tau
-\frac{1}{|Q_{r_{k}}(t,x)|}
\int_{Q_{r_k}(t,x)}u(\tau,y){\rm d}y{\rm d}\tau\right)\right|\label{3.16}\\
&=\left|\sum_{k=j}^{N-1}
\frac{1}{|Q_{r_{k+1}}(t,x)|}
\int_{Q_{r_{k+1}}(t,x)}\bar u_k(\tau,y){\rm d}y{\rm d}\tau
\right|\notag\\
&\leq\sum_{k=j}^{N-1}|Q_{r_{k+1}}(t,x)|^{-1/2}
\|\bar u_k\|_{L^2(Q_{r_{k+1}}(t,x))}\leq C R^{-2+\frac{\alpha}{2(4+\alpha)}}\sum_{k=j}^{N-1}r_k,\notag
\end{align}
where we use $Q_{r_{k+1}}(t,x)\subset Q_{r_k}(t,x)$ and $r_{k+1}=r_k/2$. By the parabolic Lebesgue differentiation theorem the backward cylinder averages converge to $u(t,x)$ for almost every $(t,x)$: each backward cylinder occupies half of the centered parabolic ball of the same radius. Thus, at each such point, letting $N\to\infty$ in \eqref{3.16} gives
\begin{equation}\label{3.17}
\begin{aligned}
\left|u(t,x)-\frac{1}{|Q_{r_j}(t,x)|}\int_{Q_{r_j}(t,x)}u(\tau,y){\rm d}y{\rm d}\tau\right|
&\leq C R^{-2+\frac{\alpha}{2(4+\alpha)}}
\sum_{k=j}^{\infty}r_k\\
&=C R^{-2+\frac{\alpha}{2(4+\alpha)}}
r_j\sum_{n=0}^{\infty}2^{-n}=2C R^{-2+\frac{\alpha}{2(4+\alpha)}}r_j,
\end{aligned}
\end{equation}
Applying \eqref{3.17} at both $(t,x)$ and $(t,x')$ gives
\begin{equation}\label{3.18}
K_2+K_3\leq8C R^{-2+\frac{\alpha}{2(4+\alpha)}}r_{j+1}.
\end{equation}

It remains to estimate $K_1$. Let
\[
E_j:=Q_{r_j}(t,x)\cap Q_{r_j}(t,x'),
\]
which implies that $|E_j|\geq cr^4_j$ due to the fact that ${\rm dist}_{\mathbb R^2}(x,x')\leq r_j$. Consequently, we have
\begin{equation}\label{3.19}
\begin{aligned}
K_1&=
\Bigg|\frac{1}{|E_j|}
\int_{E_j}\Bigg[
\left(u(\tau,y)-\frac{1}{|Q_{r_j}(t,x')|}
\int_{Q_{r_j}(t,x')}u(\tau',y'){\rm d}y'{\rm d}\tau'\right)\\
&\qquad-\left(u(\tau,y)-\frac{1}{|Q_{r_j}(t,x)|}
\int_{Q_{r_j}(t,x)}u(\tau',y'){\rm d}y'{\rm d}\tau'\right)
\Bigg]{\rm d}y{\rm d}\tau
\Bigg|\\
&\leq|E_j|^{-1/2}
\Bigg(\left\|u-\frac1{|Q_{r_j}(t,x)|}\int_{Q_{r_j}(t,x)}u(\tau',y'){\rm d}y'{\rm d}\tau'\right\|_{L^2(Q_{r_j}(t,x))}\\
&\qquad\qquad+\left\|u-\frac1{|Q_{r_j}(t,x')|}\int_{Q_{r_j}(t,x')}u(\tau',y'){\rm d}y'{\rm d}\tau'\right\|_{L^2(Q_{r_j}(t,x'))}
\Bigg)\\
&\leq C R^{-2+\frac{\alpha}{2(4+\alpha)}}r_{j+1}.
\end{aligned}
\end{equation}

Then plugging \eqref{3.18} and \eqref{3.19} into \eqref{3.15} yields that
\[
\frac{|u(t,x)-u(t,x')|}{{\rm dist}_{\mathbb R^2}(x,x')}\leq CR^{-2+\frac{\alpha}{2(4+\alpha)}},
\]
By Fubini's theorem, for almost every $t\in(S,2S)$ the set of such $x$ has full measure. The preceding bound extends by density to a locally Lipschitz representative of $u(t,\cdot)$ with the same Lipschitz bound on distances at most $R$. Hence
\begin{equation}\label{3.20}
|\nabla u(t,x)|\leq CR^{-2+\frac{\alpha}{2(4+\alpha)}},\text{ a.e. on }(t,x)\in(S,2S)\times\mathbb R^2.
\end{equation}
Furthermore, let $S_n=2^{-n-1}T$ and using $R_n=\min\left\{R_0,\sqrt{S_n}/2\right\}$ we have
\[
\|\nabla u\|_{L^{\infty}(\mathbb R^2)}\leq\left\{\begin{aligned}
&Ct^{-1+\frac{\alpha}{4(4+\alpha)}},\quad S_n\leq4R_0^2,\quad t\in(S_n,2S_n),\\
&C,\quad S_n>4R_0^2,\quad t\in(S_n,2S_n),
\end{aligned}
\right.
\]
which further leads that
\begin{equation}\label{3.21}
\|\nabla u\|_{L^{\infty}(\mathbb R^2)}\leq C\left(1+t^{-1+\frac{\alpha}{4(4+\alpha)}}\right),\text{ a.e. on }(0,T).
\end{equation}
One may check \eqref{3.1} by a direct calculation. The proof of Lemma \ref{lem:weighted-lipschitz} is completed.
\end{proof}

We are now in the stage to prove the uniqueness.

\begin{proof}[Proof of Theorem~\ref{thm:1.2}]
Let $(\rho_i,m_i)$, $i=1,2$ be two finite-energy weak solutions of \eqref{1.1} which share the same initial data
$(\rho_0,m_0)$, and set $u_i=\rho_i^{-1}m_i$.
By \eqref{3.21} for the gradient, and by \eqref{3.2} and \eqref{3.17} with $j=0$ for the velocity, we have that the following estimates hold a.e. on $(0,T)$:
\begin{equation}\label{3.22}
\begin{aligned}
&\|u_i(t)\|_{L^{\infty}(\mathbb R^2)}\leq C\left(1+t^{-\frac{1}{2}+\frac{\alpha}{4(4+\alpha)}}\right),\quad i=1,2,\\
&\|\nabla u_i(t)\|_{L^{\infty}(\mathbb R^2)}\leq C\left(1+t^{-1+\frac{\alpha}{4(4+\alpha)}}\right),\quad i=1,2.
\end{aligned}
\end{equation}
Furthermore, integrating \eqref{3.22} from $0$ to $T$ yields that
\begin{equation}\label{3.23}
\begin{aligned}
&\int_0^T\left(\|u_i(t)\|_{L^{\infty}(\mathbb R^2)}+\|\nabla u_i(t)\|_{L^{\infty}(\mathbb R^2)}\right){\rm d}t<\infty,\quad i=1,2,\\
&\int_0^Tt\left(1+\|\nabla u_i(t)\|_{L^{\infty}(\mathbb R^2)}\right)^2{\rm d}t<\infty,\quad i=1,2.
\end{aligned}
\end{equation}

Next, we perform the energy estimates in the Lagrangian coordinate framework. For $i=1,2$, let $X_i(t,y)$ be the solution of
\begin{equation}\label{3.24}
\left\{
\begin{aligned}
&\partial_tX_i(t,y)=\mathcal{U}_i(t,y):=u_i\left(t,X_i(t,y)\right),\\
&X_i(0,y)=y.
\end{aligned}
\right.
\end{equation}
By using \eqref{3.23}, we have that $X_i(t,\cdot)$ and $X_i^{-1}(t,\cdot)$ are both bi-Lipschitz maps uniformly in $t$, which allow us to pull back to the Eulerian coordinate once the energy estimates have been done in the Lagrangian coordinate framework.

We further denote the Jacobian matrix as
\begin{equation}\label{3.25}
\mathcal{F}_i(t,y):=\nabla_yX_i(t,y),\quad\mathcal{J}_i(t,y):={\rm det}\mathcal{F}_i,\quad i=1,2,
\end{equation}
which by direct calculation gives that for $i=1,2$:
\begin{equation}\label{3.26}
\left\{\begin{aligned}
&\partial_t\mathcal{F}_i(t,y)=\left(\nabla_x u_i\circ X_i(t,y)\right)\nabla_yX_i(t,y)=\nabla_y\mathcal{U}_i(t,y),\\
&\mathcal{F}_i(0,y)=I.
\end{aligned}
\right.
\end{equation}
Similarly, we also have
\begin{equation}\label{3.27}
\left\{\begin{aligned}
&\partial_t\mathcal{F}^{-1}_i(t,y)=-\mathcal{F}^{-1}_i(t,y)\left(\nabla_x u_i\circ X_i(t,y)\right),\\
&\mathcal{F}^{-1}_i(0,y)=I.
\end{aligned}
\right.
\end{equation}
By Jacobi's formula, \eqref{3.26} and $\mathcal J_i(0,y)=1$, we have
\begin{equation}\tag{3.27a}\label{3.27a}
\partial_t\mathcal J_i=\mathcal J_i\bigl((\operatorname{div}_xu_i)\circ X_i\bigr),\qquad
\mathcal J_i(t,y)=\exp\left(\int_0^t(\operatorname{div}_xu_i)(s,X_i(s,y)){\rm d}s\right).
\end{equation}
By \eqref{3.23} and \eqref{3.27a}, $C^{-1}\leq\mathcal J_i(t,y)\leq C$. Applying Gronwall's inequality to \eqref{3.26} and \eqref{3.27}, we obtain
\begin{equation}\label{3.28}
\|\mathcal{F}_i(t)\|_{L^\infty}+\|\mathcal{F}_i(t)^{-1}\|_{L^\infty}+\|\mathcal{J}_i(t)\|_{L^\infty}
+\|\mathcal{J}^{-1}_i(t)\|_{L^\infty}
\leq C,\quad i=1,2.
\end{equation}

For a smooth compactly supported Lagrangian test function $\varphi$, the Eulerian test function $\varphi\circ X_i^{-1}$ has uniformly bounded spatial support by \eqref{3.23}. The chain rule gives
\[
\begin{aligned}
\left[\partial_t(\varphi\circ X_i^{-1})+
(u_i\cdot\nabla_x)(\varphi\circ X_i^{-1})\right]\circ X_i
&=\partial_t\varphi,\\
\bigl[\nabla_x(\varphi\circ X_i^{-1})\bigr]\circ X_i
&=\nabla_y\varphi\,\mathcal F_i^{-1}.
\end{aligned}
\]
Hence $\varphi\circ X_i^{-1}$ and its first derivatives belong to $L^2$ by \eqref{3.28} and $u_i\in L^\infty(0,T;L^2)$. Smooth approximation in $H^1$ on a fixed bounded spatial set preserves the initial trace in $L^2$. This permits such tests in \eqref{1.2} and, after integrating the viscosity terms once in space, in \eqref{1.3}: $\nabla_x u_i,P(\rho_i)\in L^2$, and
\[
\int_0^T\|m_i\otimes u_i\|_{L^2(\mathbb R^2)}^2{\rm d}t
\leq\sup_{0\leq t\leq T}\|m_i(t)\|_{L^2(\mathbb R^2)}^2
\int_0^T\|u_i(t)\|_{L^\infty(\mathbb R^2)}^2{\rm d}t<\infty
\]
by \eqref{3.22}. Testing \eqref{1.2} with $\zeta\circ X_i^{-1}$, changing variables $x=X_i(t,y)$ and using $X_i(0,y)=y$, we obtain
\begin{equation}\label{3.29}
\rho_i(t,X_i(t,y))\mathcal{J}_i(t,y)=\rho_0(y),\quad i=1,2.
\end{equation}
By using \eqref{3.24}, \eqref{3.28} and a change of variables, we have
\[
\|X_i(t,\cdot)-(\cdot)\|_{L^2(\mathbb R^2)}
\leq\int_0^t\|\mathcal U_i(s)\|_{L^2(\mathbb R^2)}{\rm d}s
\leq C\int_0^t\|u_i(s)\|_{L^2(\mathbb R^2)}{\rm d}s,\quad i=1,2.
\]
By using Proposition \ref{prop:2.1} and \eqref{3.23}, we have
\begin{equation}\label{3.30}
\left\{\begin{aligned}
&\mathcal U_i\in C([0,T];L^2(\mathbb R^2))
\cap L^2(0,T;H^1(\mathbb R^2)),\\
&\mathcal F_i-I,\ \mathcal J_i-1
\in C([0,T];L^\infty(\mathbb R^2))
\cap H^1(0,T;L^2(\mathbb R^2)).
\end{aligned}
\right.
\end{equation}

Applying the same change of variables to \eqref{1.3} with test function $\varphi\circ X_i^{-1}$ and using \eqref{3.29}, we reformulate the 2--D CNS \eqref{1.1} as
\begin{equation}\label{3.31}
\left\{
\begin{aligned}
&\partial_t\left(\rho_i(t,X_i(t,y))\mathcal J_i(t,y)\right)=0,
&&(t,y)\in[0,T]\times\mathbb R^2,\\[1mm]
&\partial_t(\rho_0\mathcal U_i)
=\operatorname{div}_y\left(
\mathcal J_i
\left(\nu^1\nabla_y\mathcal U_i\mathcal F_i^{-1}
+\nu^2\operatorname{tr}\left(\nabla_y\mathcal U_i\mathcal F_i^{-1}\right)I
-P\left(\frac{\rho_0}{\mathcal J_i}\right)I
\right)\mathcal F_i^{-T}
\right),
&&(t,y)\in[0,T]\times\mathbb R^2,\\[1mm]
&\rho_i(0,X_i(0,y))=\rho_0(y),
&&y\in\mathbb R^2,\\
&\rho_0(y)\mathcal U_i(0,y)=m_0(y),
&&y\in\mathbb R^2.
\end{aligned}
\right.
\end{equation}
Denote
\[
\mathcal{W}(t,y):=X_1(t,y)-X_2(t,y),
\]
which implies that
\begin{equation}\label{3.32}
\begin{aligned}
&\partial_t\mathcal{W}=\mathcal{U}_1-\mathcal{U}_2,\quad\nabla_y\mathcal{W}=\mathcal{F}_1-\mathcal{F}_2,\\
&\mathcal{W}(0)=0,\quad\partial_t\mathcal{W}(0)=0.
\end{aligned}
\end{equation}
By using \eqref{3.31} we have
\begin{equation}\label{3.33}
\begin{aligned}
\partial_t\left[\rho_0(\mathcal U_1-\mathcal U_2)\right]
=&\nu^1\operatorname{div}_y\left(
\mathcal J_1\nabla_y\mathcal U_1\mathcal F_1^{-1}\mathcal F_1^{-T}
-\mathcal J_2\nabla_y\mathcal U_2\mathcal F_2^{-1}\mathcal F_2^{-T}
\right)\\
&+\nu^2\operatorname{div}_y\left(
\mathcal J_1\operatorname{tr}(\nabla_y\mathcal U_1\mathcal F_1^{-1})\mathcal F_1^{-T}
-\mathcal J_2\operatorname{tr}(\nabla_y\mathcal U_2\mathcal F_2^{-1})\mathcal F_2^{-T}
\right)\\
&-\operatorname{div}_y\left(
\mathcal J_1P\left(\frac{\rho_0}{\mathcal J_1}\right)\mathcal F_1^{-T}
-\mathcal J_2P\left(\frac{\rho_0}{\mathcal J_2}\right)\mathcal F_2^{-T}
\right).
\end{aligned}
\end{equation}
By \eqref{3.29}, \eqref{3.30} and \eqref{3.32}, we have that
$$
\begin{aligned}
    &\partial_t\mathcal W \in C([0,T];L^2(\mathbb R^2))\cap L^2(0,T;H^1(\mathbb R^2)),\\
    &\partial_t(\rho_0\partial_t\mathcal W)\in L^2(0,T;H^{-1}(\mathbb R^2)),
\end{aligned}
$$
which further gives that the following inner product identity is valid:
\[
\left\langle\partial_t(\rho_0\partial_t\mathcal W),\partial_t\mathcal W\right\rangle
=\frac12\frac{{\rm d}}{{\rm d}t}\int_{\mathbb R^2}\rho_0|\partial_t\mathcal W|^2{\rm d}y.
\]

Testing \eqref{3.33} by $\partial_t\mathcal W$ and substituting $\nabla_y\mathcal U_1=\nabla_y\partial_t\mathcal W+\nabla_y\mathcal U_2$, we obtain, for almost every $t\in(0,T)$,
\begin{equation}\label{3.34}
\begin{aligned}
&\frac12\frac{{\rm d}}{{\rm d}t}\int_{\mathbb R^2}\rho_0|\partial_t\mathcal W|^2{\rm d}y\\
&\quad+\int_{\mathbb R^2}\mathcal J_1\left(
\nu^1|\nabla_y\partial_t\mathcal W\mathcal F_1^{-1}|^2
+\nu^2|\operatorname{tr}(\nabla_y\partial_t\mathcal W\mathcal F_1^{-1})|^2\right){\rm d}y\\
&=-\nu^1\int_{\mathbb R^2}\nabla_y\mathcal U_2
\left(\mathcal J_1\mathcal F_1^{-1}\mathcal F_1^{-T}
-\mathcal J_2\mathcal F_2^{-1}\mathcal F_2^{-T}\right):\nabla_y\partial_t\mathcal W{\rm d}y\\
&\quad-\nu^2\int_{\mathbb R^2}\left(
\mathcal J_1\operatorname{tr}(\nabla_y\mathcal U_2\mathcal F_1^{-1})\mathcal F_1^{-T}
-\mathcal J_2\operatorname{tr}(\nabla_y\mathcal U_2\mathcal F_2^{-1})\mathcal F_2^{-T}
\right):\nabla_y\partial_t\mathcal W{\rm d}y\\
&\quad+\int_{\mathbb R^2}P\left(\frac{\rho_0}{\mathcal J_1}\right)
\left(\mathcal J_1\mathcal F_1^{-T}-\mathcal J_2\mathcal F_2^{-T}\right)
:\nabla_y\partial_t\mathcal W{\rm d}y\\
&\quad+\int_{\mathbb R^2}\mathcal J_2
\left(P\left(\frac{\rho_0}{\mathcal J_1}\right)-P\left(\frac{\rho_0}{\mathcal J_2}\right)\right)
\mathcal F_2^{-T}:\nabla_y\partial_t\mathcal W{\rm d}y\\
&=:II_1+II_2+II_3+II_4.
\end{aligned}
\end{equation}
By \eqref{3.27a}, \eqref{3.28} and $\nu^1,\nu^2>0$, the dissipation satisfies
\[
\begin{aligned}
&\int_{\mathbb R^2}\mathcal J_1\left(
\nu^1|\nabla_y\partial_t\mathcal W\mathcal F_1^{-1}|^2+
\nu^2|\operatorname{tr}(\nabla_y\partial_t\mathcal W\mathcal F_1^{-1})|^2\right){\rm d}y\\
&\geq\nu^1\int_{\mathbb R^2}\mathcal J_1|\nabla_y\partial_t\mathcal W\mathcal F_1^{-1}|^2{\rm d}y
\geq c\|\nabla_y\partial_t\mathcal W(t)\|_{L^2(\mathbb R^2)}^2,
\end{aligned}
\]
where $c:=\nu^1/(\|\mathcal J_1^{-1}\|_{L^\infty((0,T)\times\mathbb R^2)}
\|\mathcal F_1\|_{L^\infty((0,T)\times\mathbb R^2)}^2)>0$.

To estimate the right-hand side of \eqref{3.34}, we first use $\mathcal F_1-\mathcal F_2=\nabla_y\mathcal W$. Expanding the difference of the two-dimensional determinants and using \eqref{3.28}, we have
\begin{equation}\label{3.35}
\begin{aligned}
&|\mathcal J_1-\mathcal J_2|
=|\det\mathcal F_1-\det\mathcal F_2|
\leq C(|\mathcal F_1|+|\mathcal F_2|)|\mathcal F_1-\mathcal F_2|
\leq C|\nabla_y\mathcal W|,\\
&|\mathcal F_1^{-1}-\mathcal F_2^{-1}|
=|\mathcal F_1^{-1}(\mathcal F_2-\mathcal F_1)\mathcal F_2^{-1}|
\leq C|\nabla_y\mathcal W|,\\
&|\mathcal J_1\mathcal F_1^{-T}-\mathcal J_2\mathcal F_2^{-T}|
\leq|\mathcal J_1-\mathcal J_2||\mathcal F_1^{-T}|
+\mathcal J_2|\mathcal F_1^{-T}-\mathcal F_2^{-T}|
\leq C|\nabla_y\mathcal W|.
\end{aligned}
\end{equation}

We first estimate the viscous term $II_1$. Using \eqref{3.35} and $\nabla_y\mathcal U_2=((\nabla_xu_2)\circ X_2)\mathcal F_2$ in \eqref{3.26}, we obtain
\begin{equation}\label{3.36}
\begin{aligned}
|II_1|
&\leq\nu^1\int_{\mathbb R^2}|\nabla_y\mathcal U_2|
\Bigl(|\mathcal F_1^{-1}-\mathcal F_2^{-1}||\mathcal J_1\mathcal F_1^{-T}|\\
&\qquad+|\mathcal F_2^{-1}||\mathcal J_1\mathcal F_1^{-T}-\mathcal J_2\mathcal F_2^{-T}|
\Bigr)|\nabla_y\partial_t\mathcal W|{\rm d}y\\
&\leq C\int_{\mathbb R^2}|\nabla_y\mathcal U_2||\nabla_y\mathcal W||\nabla_y\partial_t\mathcal W|{\rm d}y\\
&\leq C\|\nabla_xu_2(t)\|_{L^\infty(\mathbb R^2)}
\|\nabla_y\mathcal W(t)\|_{L^2(\mathbb R^2)}
\|\nabla_y\partial_t\mathcal W(t)\|_{L^2(\mathbb R^2)}.
\end{aligned}
\end{equation}
For $II_2$, splitting the difference of the traces and using \eqref{3.35} gives
\begin{equation}\label{3.37}
\begin{aligned}
|II_2|
&\leq\nu^2\int_{\mathbb R^2}
\Bigl(|\operatorname{tr}(\nabla_y\mathcal U_2(\mathcal F_1^{-1}-\mathcal F_2^{-1}))|
|\mathcal J_1\mathcal F_1^{-T}|\\
&\qquad+|\operatorname{tr}(\nabla_y\mathcal U_2\mathcal F_2^{-1})|
|\mathcal J_1\mathcal F_1^{-T}-\mathcal J_2\mathcal F_2^{-T}|
\Bigr)|\nabla_y\partial_t\mathcal W|{\rm d}y\\
&\leq C\int_{\mathbb R^2}|\nabla_y\mathcal U_2|
\left(|\mathcal F_1^{-1}-\mathcal F_2^{-1}|
+|\mathcal J_1\mathcal F_1^{-T}-\mathcal J_2\mathcal F_2^{-T}|\right)
|\nabla_y\partial_t\mathcal W|{\rm d}y\\
&\leq C\|\nabla_xu_2(t)\|_{L^\infty(\mathbb R^2)}
\|\nabla_y\mathcal W(t)\|_{L^2(\mathbb R^2)}
\|\nabla_y\partial_t\mathcal W(t)\|_{L^2(\mathbb R^2)}.
\end{aligned}
\end{equation}

It remains to estimate the pressure terms. By \eqref{3.29}, $\rho_0/\mathcal J_i\in[c_1,c_2]$. By \eqref{3.27a} and \eqref{3.28}, $\mathcal J_1\mathcal J_2$ is bounded away from zero. Using the boundedness and Lipschitz continuity of $P$ on $[c_1,c_2]$, \eqref{3.28} and \eqref{3.35}, we have
\begin{equation}\label{3.38}
\begin{aligned}
|II_3|
&\leq\int_{\mathbb R^2}
\left|P\left(\frac{\rho_0}{\mathcal J_1}\right)\right|
|\mathcal J_1\mathcal F_1^{-T}-\mathcal J_2\mathcal F_2^{-T}|
|\nabla_y\partial_t\mathcal W|{\rm d}y\\
&\leq C\int_{\mathbb R^2}|\nabla_y\mathcal W||\nabla_y\partial_t\mathcal W|{\rm d}y
\leq C\|\nabla_y\mathcal W(t)\|_{L^2(\mathbb R^2)}
\|\nabla_y\partial_t\mathcal W(t)\|_{L^2(\mathbb R^2)},\\
|II_4|
&\leq\operatorname{Lip}_{[c_1,c_2]}(P)\int_{\mathbb R^2}
\mathcal J_2|\mathcal F_2^{-T}|
\frac{\rho_0|\mathcal J_1-\mathcal J_2|}{\mathcal J_1\mathcal J_2}
|\nabla_y\partial_t\mathcal W|{\rm d}y\\
&\leq C\int_{\mathbb R^2}|\mathcal J_1-\mathcal J_2||\nabla_y\partial_t\mathcal W|{\rm d}y
\leq C\|\nabla_y\mathcal W(t)\|_{L^2(\mathbb R^2)}
\|\nabla_y\partial_t\mathcal W(t)\|_{L^2(\mathbb R^2)}.
\end{aligned}
\end{equation}

Substituting \eqref{3.36}--\eqref{3.38} into \eqref{3.34} and applying Young's inequality, we obtain
\begin{equation}\label{3.39}
\begin{aligned}
&\frac12\frac{{\rm d}}{{\rm d}t}\int_{\mathbb R^2}\rho_0|\partial_t\mathcal W|^2{\rm d}y
+c\|\nabla_y\partial_t\mathcal W(t)\|_{L^2(\mathbb R^2)}^2\\
&\leq |II_1|+|II_2|+|II_3|+|II_4|\\
&\leq C\left(1+\|\nabla_xu_2(t)\|_{L^\infty(\mathbb R^2)}\right)
\|\nabla_y\mathcal W(t)\|_{L^2(\mathbb R^2)}
\|\nabla_y\partial_t\mathcal W(t)\|_{L^2(\mathbb R^2)}\\
&\leq\frac c2\|\nabla_y\partial_t\mathcal W(t)\|_{L^2(\mathbb R^2)}^2
+C\left(1+\|\nabla_xu_2(t)\|_{L^\infty(\mathbb R^2)}\right)^2
\|\nabla_y\mathcal W(t)\|_{L^2(\mathbb R^2)}^2.
\end{aligned}
\end{equation}
Since $\mathcal F_1(0)=\mathcal F_2(0)=I$, \eqref{3.26} and \eqref{3.32} give, by the Cauchy--Schwarz inequality in time,
\[
\begin{aligned}
\|\nabla_y\mathcal W(s)\|_{L^2(\mathbb R^2)}^2
&=\left\|\int_0^s\nabla_y\partial_\tau\mathcal W(\tau){\rm d}\tau\right\|_{L^2(\mathbb R^2)}^2
\leq\left(\int_0^s\|\nabla_y\partial_\tau\mathcal W(\tau)\|_{L^2(\mathbb R^2)}{\rm d}\tau\right)^2\\
&\leq s\int_0^s\|\nabla_y\partial_\tau\mathcal W(\tau)\|_{L^2(\mathbb R^2)}^2{\rm d}\tau.
\end{aligned}
\]
Absorbing the first term on the right of the last line of \eqref{3.39}, integrating from $0$ to $t$ and using $\partial_t\mathcal W(0)=0$, we obtain
\begin{equation}\label{3.40}
\begin{aligned}
&\frac12\int_{\mathbb R^2}\rho_0|\partial_t\mathcal W(t)|^2{\rm d}y
+\frac c2\int_0^t\|\nabla_y\partial_s\mathcal W(s)\|_{L^2(\mathbb R^2)}^2{\rm d}s\\
&\leq C\int_0^t\left(1+\|\nabla_xu_2(s)\|_{L^\infty(\mathbb R^2)}\right)^2
\|\nabla_y\mathcal W(s)\|_{L^2(\mathbb R^2)}^2{\rm d}s\\
&\leq C\int_0^t s\left(1+\|\nabla_xu_2(s)\|_{L^\infty(\mathbb R^2)}\right)^2
\left(\int_0^s\|\nabla_y\partial_\tau\mathcal W(\tau)\|_{L^2(\mathbb R^2)}^2{\rm d}\tau\right){\rm d}s.
\end{aligned}
\end{equation}
By \eqref{3.23}, $s(1+\|\nabla_xu_2(s)\|_{L^\infty(\mathbb R^2)})^2\in L^1(0,T)$. Applying Gronwall's inequality in \eqref{3.40} to the accumulated dissipation gives
\[
\int_0^t\|\nabla_y\partial_s\mathcal W(s)\|_{L^2(\mathbb R^2)}^2{\rm d}s=0,\quad 0\leq t\leq T.
\]
Substituting this into \eqref{3.40} and using $\rho_0\geq c_1>0$, we obtain $\partial_t\mathcal W=0$. Since $\mathcal W(0)=0$, \eqref{3.32} yields $X_1=X_2$ and $\mathcal U_1=\mathcal U_2$. By \eqref{3.24} and \eqref{3.29}, changing variables back by the inverse of the common flow gives
\[
\rho_1=\rho_2,\quad m_1=m_2\quad\text{a.e. on }[0,T]\times\mathbb R^2.
\]
This completes the proof of Theorem \ref{thm:1.2}.

\end{proof}

\medskip
\section{Conclusion and Discussion}\label{sec:4}
We now give a brief conclusion and discussion on the new framework proposed in this paper to prove the uniqueness of finite-energy weak solutions to the compressible viscous fluid models. Firstly, we observe that the additional spatial H\"older regularity of the density can yield an automatic regularity--lifting mechanism for the momentum (Proposition \ref{prop:2.1}). On this basis, combined with the Lagrangian coordinates and energy estimates, we prove the uniqueness of finite-energy weak solutions to the 2--D CNS in $\mathbb R^2$, provided that the density bounds strictly away from vacuum (Theorem \ref{thm:1.2}).

Next, we present the following flowchart to outline the proof of Theorem \ref{thm:1.2}.
\medskip
\begin{center}
\begin{tikzpicture}[node distance=3mm]

\tikzset{
  box/.style={
    draw=black,
    fill=none,
    rounded corners=2mm,
    text width=9.5cm,
    align=left,
    inner sep=6pt,
    font=\scriptsize
  },
  liftbox/.style={
    box,
    draw=black,
    fill=none
  },
  result/.style={
    box,
    draw=black,
    fill=none
  },
  arrow/.style={
    -{Stealth[length=2mm]},
    draw=black,
    line width=0.8pt
  }
}

\node[box] (density) {
  \textbf{H\"older density control}
  \hfill
  \[
  \|\rho(t)-\rho(s)\|_\infty
  \leq C|t-s|^{\alpha/(2+\alpha)},
  \qquad \hfill \textit{(2.3)--(2.8)}.
  \]
};

\node[liftbox, below=of density] (kinetic) {
  \textbf{Local kinetic-energy estimates}
  \hfill \textit{Lemma~\ref{lem:2.2}}\\
  A mean-free test potential and a time cutoff yield
  \[\displaystyle
  \int_{Q_r}|u|^2\,dx\,dt
  \leq C r^{2+\frac{\alpha}{4+\alpha}},
  \qquad \hfill \textit{(2.9)--(2.27)}.
  \]
};

\node[liftbox, below=of kinetic] (lift) {
  \textbf{Recover energy regularity}
  \hfill
  \textit{Lemma~\ref{lem:2.3} and Proposition~\ref{prop:2.1}}\\
  The local bound gives
  \(\displaystyle
  \|ug\|_{L^2_{t,x}}
  \leq C\|g\|_{\mathcal H^s_{\rm par}},
  \quad
  s>1-\frac{\alpha}{2(4+\alpha)}.
  \)
  Galerkin approximation and an adjoint estimate then yield
  \(\displaystyle u\in C_tL^2_x\cap L^2_tH^1_x.\)
  \hfill \textit{(2.28), (2.40)--(2.54)}
};

\node[liftbox, below=of lift] (campanato) {
  \textbf{Campanato-type estimate to obtain higher regularity}
  \hfill \textit{Lemma~\ref{lem:weighted-lipschitz}}\\
  Freezing the density and iterating local oscillation estimates gives
  \[\displaystyle
  \|\nabla u(t)\|_\infty
  \leq C\left(1+t^{-1+\frac{\alpha}{4(4+\alpha)}}\right)
  \in L^1(0,T),
  \qquad \hfill \textit{(3.14)--(3.23)}.
  \]
};

\node[result, below=of campanato] (unique) {
  \textbf{Lagrangian comparison and uniqueness}
  \hfill \textit{Theorem~\ref{thm:1.2}}\\
  The integrable Lipschitz bound gives bi-Lipschitz flows.
  A difference energy estimate and Gronwall's inequality imply
  \(X_1=X_2\), hence \(\rho_1=\rho_2\) and \(m_1=m_2\).
  \hfill \textit{(3.24)--(3.40)}
};

\draw[arrow] (density) -- (kinetic);
\draw[arrow] (kinetic) -- (lift);
\draw[arrow] (lift) -- (campanato);
\draw[arrow] (campanato) -- (unique);

\node[
  fit=(density)(kinetic)(lift),
  inner sep=0pt
] (liftgroup) {};

\node[
  draw=black,
  fill=none,
  rounded corners=2mm,
  text width=2.5cm,
  align=center,
  inner sep=5pt,
  font=\scriptsize,
  anchor=east
] at ([xshift=-12mm]liftgroup.west)
  {Automatic\\regularity-lifting\\mechanism};

\draw[
  decorate,
  decoration={brace,amplitude=5pt,mirror},
  draw=black,
  line width=0.8pt
]
  ([xshift=-4mm]liftgroup.north west) --
  ([xshift=-4mm]liftgroup.south west);

\end{tikzpicture}
\end{center}
\medskip

Moreover, our further study shows that the automatic regularity--lifting mechanism may be universal for many compressible viscous fluids. We list five equations that are widely used in physics and engineering. For each of them, we force ChatGPT 6.3 Astra, a large language model from OpenAI, to apply the automatic regularity--lifting mechanism developed in this paper, and in all cases we obtain uniqueness of finite-energy weak solutions.
\medskip
\begin{table}[H]
\centering
\caption{Weak formulations for five compressible systems on $\mathbb R^2$}
\label{tab:five-compressible-systems}

\ifdim\linewidth<415pt
  \fontsize{7}{9}
\else
  \fontsize{8}{10}
\fi
\selectfont

\setlength{\tabcolsep}{2pt}
\renewcommand{\arraystretch}{1.22}

\newcommand{\DivF}{\operatorname{div}}
\newcommand{\WF}{\mathcal W}

\newcommand{\Fcell}[1]{%
  \begin{tabular}[t]{@{}l@{}}#1\end{tabular}}

\newcommand{\Fhead}[2]{%
  \textbf{#1}&
  \multicolumn{2}{l@{}}{\Fcell{#2}}\\[3pt]}

\newcommand{\Frule}{%
  \noalign{\vskip 4pt\hrule height .32pt\vskip 4pt}}

\newcommand{\Frow}[3]{%
  \Frule\Fcell{#1}&\Fcell{#2}&\Fcell{#3}\\}

\begin{tabular*}{\linewidth}{@{\extracolsep{\fill}}lll@{}}
\noalign{\hrule height .85pt\vskip 5pt}


\Fhead{Shared equations}{
  $\partial_t\rho+\DivF m=0,\qquad m=\rho u$\\
  $\partial_t m+\DivF(m\otimes u)+\nabla P(\rho)
    =\DivF\mathbb S(u)+F$
}

\Fhead{Solution class}{
  $0<c_1\le\rho\le c_2,\quad
   \rho\in C_tC_x^\alpha,\quad
   m\in C_tL_x^2,\quad
   \rho-\rho_\infty\in L_t^\infty L_x^2,\quad
   0<\alpha<1$
}

\noalign{\vskip 2pt\hrule height .55pt\vskip 4pt}

\textbf{System and fields}
& \textbf{Force and field equations}
& \textbf{Weak formulation and data}\\


\Frow{
  \textbf{Boussinesq}\\
  $(\rho,m,\theta)$
}{
  $F=\rho\theta e_2,\quad e_2=(0,1)$\\
  $\partial_t(\rho\theta)+\DivF(m\theta)
   =\kappa\Delta\theta$
}{
  $\theta\in C_tL_x^2,\quad\theta_0\in L_x^2$\\
  $\langle F,\varphi\rangle
   =\int_Q\rho\theta e_2\cdot\varphi$\\
  $\WF_\psi(\rho\theta,m\theta)
   +\kappa\int_Q\theta\Delta\psi=0$
}


\Frow{
  \ifdim\linewidth<415pt
    \textbf{MHD}
  \else
    \textbf{Magnetohydrodynamics}\\
    \textbf{(MHD)}
  \fi\\
  $(\rho,m,B)$
}{
  $F=\DivF S(B),\quad\DivF B=0$\\
  $\partial_t B+\DivF J=\eta\Delta B$\\
  $J=B\otimes u-u\otimes B$\\
  $S(B)=B\otimes B-\tfrac12|B|^2I_2$
}{
  $B\in C_tL_x^2,\ B_0\in L_x^2\cap\dot H_x^{-1},
   \ \DivF B_0=0$\\
  $\rho_0-\rho_\infty\in L_x^1,\quad
   \rho-\rho_\infty\in L_t^\infty L_x^1$\\
  $\langle F,\varphi\rangle
   =-\int_Q S(B):\nabla\varphi$\\
  $\WF_\varphi(B,J)+\eta\int_Q B\cdot\Delta\varphi=0$
}


\Frow{
  \textbf{Micropolar}\\
  $(\rho,m,w)$
}{
  $F=2\kappa\nabla^\perp w$\\
  $\partial_t(\rho w)+\DivF(mw)+4\kappa w$\\
  $\qquad{}=\varepsilon\Delta w
   +2\kappa\nabla^\perp\cdot u$
}{
  $w\in C_tL_x^2,\quad w_0\in L_x^2$\\
  $\langle F,\varphi\rangle
   =-2\kappa\int_Q w\,(\nabla^\perp\cdot\varphi)$\\
  $\WF_\psi(\rho w,mw)
   +\varepsilon\int_Q w\Delta\psi$\\
  $\qquad{}=\int_Q(4\kappa w\psi
   +2\kappa u\cdot\nabla^\perp\psi)$
}


\Frow{
  \textbf{Navier--Stokes--}\\
  \textbf{Korteweg (NSK)}\\
  $(\rho,m)$
}{
  $F=\kappa\rho\nabla\Delta\rho=-\kappa\DivF K$\\
  $K=\nabla\rho\otimes\nabla\rho$\\
  $\qquad{}-(\rho\Delta\rho
   +\tfrac12|\nabla\rho|^2)I_2$
}{
  $\rho-\rho_\infty\in C_tL_x^2
   \cap L_t^\infty H_x^1\cap L_t^2H_x^2$\\
  $\langle F,\varphi\rangle
   =\kappa\int_Q K:\nabla\varphi$
}


\Frow{
  \textbf{Navier--Stokes--}\\
  \textbf{Poisson (NSP)}\\
  $(\rho,m,E)$
}{
  $F=\rho E,\quad E=\nabla\Phi$\\
  $\DivF E=\rho-\rho_\infty,\quad
   \nabla^\perp\cdot E=0$
}{
  $E\in C_tL_x^2,\quad E(0)=E_0\in L_x^2$\\
  $\DivF E_0=\rho_0-\rho_\infty,\quad
   \nabla^\perp\cdot E_0=0$\\
  $\langle F,\varphi\rangle=\int_Q\rho E\cdot\varphi$\\
  $\int_Q(E\cdot\nabla\psi+(\rho-\rho_\infty)\psi)=0$
}

\noalign{\vskip 5pt\hrule height .85pt}
\end{tabular*}


\par\vspace{6pt}
\begin{minipage}{\linewidth}

\setlength{\parindent}{0pt}
\setlength{\parskip}{3pt}
\setlength{\abovedisplayskip}{3pt}
\setlength{\belowdisplayskip}{3pt}
\setlength{\abovedisplayshortskip}{3pt}
\setlength{\belowdisplayshortskip}{3pt}

\textbf{Weak identities.}
Let $Q=(0,T)\times\mathbb R^2$ and
$C_tX=C([0,T];X)$.
For $\psi\in C_c^\infty([0,T)\times\mathbb R^2)$, set
\[
  \WF_\psi(q,J)
  =\int_Q(q\,\partial_t\psi+J\cdot\nabla\psi)\,dx\,dt
  +\int_{\mathbb R^2}q_0\psi(0)\,dx .
\]
For vector tests $\varphi$, sum over components.
All five systems satisfy
\[
  \WF_\psi(\rho,m)=0,\qquad
  \WF_\varphi(m,m\otimes u)
  +\int_Q\bigl(P(\rho)\DivF\varphi
  +u\cdot\DivF\mathbb S(\varphi)\bigr)
  +\langle F,\varphi\rangle=0 .
\]
Spatial constraints hold in distributions at each time.
No energy inequality or bound on $\nabla u$ is assumed.

\textbf{Initial data.}
$q_0=q(0)$, \quad
$\rho_0\in C_x^\alpha$, \quad
$\rho_0-\rho_\infty,m_0\in L_x^2$, \quad
$\rho_0(x)\to\rho_\infty$ as $|x|\to\infty$.

\textbf{Viscous stress.}
$\mathbb S(u)=a(\nabla u+(\nabla u)^{\mathsf T})
+(b-a)(\DivF u)I_2$,
\quad $a>0$, \quad $a+b>0$.

\textbf{Coefficients.}
$(a,b)=(\nu,\nu+\lambda)$ for Boussinesq, NSK and NSP,
$(\nu^1,\nu^2)$ for MHD, and
$(\mu+\kappa,\lambda+\mu-\kappa)$ for micropolar flow.
Assume $\mu,\kappa,\eta,\varepsilon>0$ where applicable
and $b>0$ for Boussinesq and NSP.

\textbf{Conventions.}
$P\in\operatorname{Lip}([c_1,c_2])$,
\quad $P(\rho_\infty)=0$,
\quad $\nabla^\perp=(-\partial_2,\partial_1)$.

\end{minipage}
\end{table}
\newpage

We also compare the technical differences between the treatment of each equations and that of the CNS.
\medskip
\begin{table}[H]
\caption{Uniqueness and the difference from CNS}
\label{tab:five-techniques}
\centering

\ifdim\linewidth<415pt
  \fontsize{7}{9}
\else
  \fontsize{8}{10}
\fi
\selectfont

\setlength{\tabcolsep}{2pt}
\renewcommand{\arraystretch}{1.22}

\newcommand{\Fcell}[1]{%
  \begin{tabular}[t]{@{}l@{}}#1\end{tabular}}

\newcommand{\Frow}[3]{%
  \noalign{\vskip 4pt\hrule height .32pt\vskip 4pt}%
  \textbf{#1}&\Fcell{#2}&\Fcell{#3}\\}

\begin{tabular*}{\linewidth}{@{\extracolsep{\fill}}lll@{}}
\noalign{\hrule height .85pt\vskip 5pt}

\textbf{System}
& \textbf{Regularity lifting}
& \textbf{Uniqueness}\\


\Frow{Boussinesq}{
  Lift $u$, then $\theta$. Moser iteration gives\\
  $\sqrt t\,\|\theta(t)\|_\infty
   \lesssim\|\theta_0\|_2$.
}{
  $\operatorname*{ess\,sup}_{0<t<h}
   t\|\nabla\theta(t)\|_\infty\to0$
  as $h\downarrow0$.\\
  Apply Hardy's inequality in time.
}


\Frow{MHD}{
  The stream function gives $B\in L^4_{t,x}$.\\
  Recover $\nabla u\in L^2_{t,x}$, then use\\
  $u,B\in L^4_{t,x}$ to obtain $\nabla B\in L^2_{t,x}$.
}{
  Use $\dot H^{-1}$ estimates near $t=0$ and\\
  $\sqrt t\,\nabla(u,B)\in L_t^2L_x^\infty$.
  Compare $u$\\
  along the flow and $B$ at fixed points.
}


\Frow{Micropolar}{
  Rotational terms cancel for $(u,w)$.\\
  The Campanato estimate for $u$\\
  gains a factor $R$ on $\|w\|_{L^2(Q_R)}$.
}{
  $\operatorname*{ess\,sup}_{0<t<h}
   t\|\nabla w(t)\|_\infty\to0$
  as $h\downarrow0$.\\
  Apply Hardy's inequality in time.
}


\Frow{NSK}{
  Local bounds on $\nabla\rho$ control the\\
  Korteweg stress. No Campanato\\
  iteration is needed.
}{
  Test with $(m_1-m_2)/\rho_1$ and\\
  $\nabla(\rho_1-\rho_2)$ in Eulerian coordinates.\\
  Apply Osgood's lemma.
}


\Frow{NSP}{
  Elliptic Schauder estimates give\\
  $E\in L_t^\infty W_x^{1,\infty}$.
}{
  Interpolate between flows to control\\
  $\|E_1-E_2\|_2
   =\|\rho_1-\rho_2\|_{\dot H^{-1}}$.
}

\noalign{\vskip 5pt\hrule height .85pt}
\end{tabular*}

\end{table}
\medskip

Finally, we remark that in the periodic setting some of the conditions can be removed.

\begin{table}[H]
\caption{Periodic finite-energy weak solutions}
\label{tab:five-periodic}

\begin{remark}
\normalfont
On $\mathbb T^2$, the following conditions can be removed.

\par\smallskip
\centering

\ifdim\linewidth<415pt
  \fontsize{7}{9}
\else
  \fontsize{8}{10}
\fi
\selectfont

\setlength{\tabcolsep}{2pt}
\renewcommand{\arraystretch}{1.22}

\newcommand{\Fcell}[1]{%
  \begin{tabular}[t]{@{}l@{}}#1\end{tabular}}

\newcommand{\Frow}[3]{%
  \noalign{\vskip 4pt\hrule height .32pt\vskip 4pt}%
  \textbf{#1}&\Fcell{#2}&\Fcell{#3}\\}

\begin{tabular*}{\linewidth}{@{\extracolsep{\fill}}lll@{}}
\noalign{\hrule height .85pt\vskip 5pt}

\textbf{System}
& \textbf{Removable conditions}
& \textbf{$\mathbb T^2$ setting}\\


\Frow{All five}{
  $\rho_0(x)\to\rho_\infty$ as $|x|\to\infty$,
  \quad$P(\rho_\infty)=0$\\
  $\rho_0-\rho_\infty\in L_x^2,\quad
   \rho-\rho_\infty\in L_t^\infty L_x^2$
}{
  $\rho\in C_tL_x^p$ for $1\le p\le\infty$.\\
  Pressure is defined up to a constant.
}


\Frow{Boussinesq}{
  ---
}{
  $\theta\in C_tL_x^2$.
}


\Frow{MHD}{
  $\rho_0-\rho_\infty\in L_x^1,\quad
   \rho-\rho_\infty\in L_t^\infty L_x^1$\\
  $B_0\in\dot H_x^{-1}$
}{
  $B_0=\overline B_0+\nabla^\perp A_0$,
  \quad$A_0\in H_x^1$.\\
  The mean $\overline B_0$ is arbitrary.
}


\Frow{Micropolar}{
  ---
}{
  $w\in C_tL_x^2$.
}


\Frow{NSK}{
  $\rho-\rho_\infty\in C_tL_x^2$
}{
  Retain $\rho\in L_t^\infty H_x^1
  \cap L_t^2H_x^2$.
}


\Frow{NSP}{
  $E_0\in L_x^2,\quad E\in C_tL_x^2$\\
  as independent assumptions.
}{
  $\overline{\rho_0}=\rho_\infty,
   \quad\overline E(t)=0$.\\
  The periodic Poisson equation fixes $E$.
}

\noalign{\vskip 5pt\hrule height .85pt}
\end{tabular*}

\end{remark}
\end{table}

Here we only briefly introduce the results and the overall technical route. The uniqueness results for the five systems listed in the tables have been posted on GitHub, where the proofs can be found.
\newpage
\noindent\textbf{Author Contributions.} Haobin Li and Peng Qu wrote the manuscript. All authors worked equally on producing the article.\\

\noindent{\bf Acknowledgment.} This work is supported by the National Natural Science Foundation of China. Haobin Li and Peng Qu  thanks the support by NSFC (No. 62588101, 12431007).\\

\noindent{\bf Conflict of interest.} The authors declare that they have no conflict of interest. \\

\noindent{\bf AI assistance.} The authors used ChatGPT 6.3 Astra to check the language and grammar of the manuscript, and also used it to assist in producing the flowchart and table in Section \ref{sec:4}. In addition, the authors declare that they forced ChatGPT 6.3 Astra to apply the automatic regularity--lifting mechanism developed in this paper to study the uniqueness of finite-energy weak solutions for five classes of compressible viscous fluids (Boussinesq, MHD, Micropolar, NSK and NSP), and that the corresponding results have been posted on GitHub (https://github.com/HonnpinLi/Automatic-regularity-lifting-of-2D-compressible-viscous-fluids).\\

\noindent{\bf Data availability statement.} Data sharing is applicable to this article. The authors state that their results and data on the uniqueness of other compressible viscous fluids, obtained using ChatGPT 6.3 Astra, are fully available on GitHub(https://github.com/HonnpinLi/Automatic-regularity-lifting-of-2D-compressible-viscous-fluids).
\bibliographystyle{abbrv}  
\bibliography{Ref}  
\end{document}